\documentclass[10pt]{article}

\title{Beyond regular variation: The Williamson transform and Kendall renewal through Matuszewska indices}
\author{Meitner Cadena \\
Isla Marchena N52-43, Quito, Ecuador}
\date{\today}

\usepackage{amsmath,amssymb,amsthm,mathtools}

\newcommand{\bF}{\bar F}
\newcommand{\bG}{\bar G}
\newcommand{\RV}{\mathrm{RV}}

\newcommand{\ploc}{\mathrm{loc}}

\newtheorem{theorem}{Theorem}[section]
\newtheorem{lemma}[theorem]{Lemma}
\newtheorem{proposition}[theorem]{Proposition}
\newtheorem{corollary}[theorem]{Corollary}
\theoremstyle{definition}
\newtheorem{definition}[theorem]{Definition}
\newtheorem{example}[theorem]{Example}
\newtheorem{examples}[theorem]{Examples}
\theoremstyle{remark}
\newtheorem{remark}[theorem]{Remark}

\usepackage[T1]{fontenc}
\usepackage[utf8]{inputenc}
\usepackage{enumitem}
\usepackage[numbers]{natbib}

\begin{document}
	\maketitle
	
\begin{abstract}
	Regular variation of the Williamson transform is well understood when the tail itself is regularly varying. Seneta's conjecture, Kevei's proof, and the Omey–Cadena equivalences all fall naturally within this setting, and Blackwell's theorem for Kendall's renewal function $R$ is known only under regular variation or a sufficient window-mass condition. Beyond that, the toolkit is missing. Blackwell-type laws outside regular variation call for a calculus of indices and a theory of lower truncated moments, and neither exists past the regularly varying case. How far the Blackwell law extends, and when it fails, is therefore unknown. We fill these gaps with Matuszewska-type indices. The ratio $\bG\big/\bF$ stays bounded exactly when $\bF$ cannot decay as fast as $x^{-\alpha}$, a converse to Breiman-type results. The transform $\bG$ is consistently varying for every $F$, so class membership cannot be pulled back. For the lower truncated moments, we compute growth indices and show where equality in them fails. For $R$ we prove the exact representation $R=(1+h)\big/\bG$, where $h$ is the probability that a product exceeding $x$ owes its size to the Pareto factor. It yields an elementary renewal theorem with no moment assumption and rates that reach an infinite $\alpha$-th moment. The Blackwell relation is equivalent to one window-mass condition, upgrading the known sufficient one, and regular variation of $R$ alone does not suffice. When $\bG$ is only O-regularly varying, the relation survives locally with a slope $\alpha h(x)$ that oscillates forever. Examples show that each hypothesis is needed.
\end{abstract}


\vspace{10mm}

Highlights:
\begin{itemize}
	\item Elementary renewal theorem for Kendall’s renewal function without moment conditions.
	\item Blackwell law characterized exactly by a window-mass condition on the tail.
	\item Local Blackwell law with oscillating slope beyond regular variation.
\end{itemize}

\section{Introduction}

How far can regular variation be relaxed in the renewal theory of Kendall's renewal function $R$? The Blackwell and elementary renewal theorems for $R$ are known under regular variation or moment conditions \cite{JMNO20,CJO22}, and the surrounding limit theory for Kendall random walks and the extremal Markov processes they drive is developed in \cite{AJO23}. Outside that setting little is known.

Fix $\alpha>0$ and a distribution function $F$ on $[0,\infty)$ with tail $\bF=1-F$. The Williamson transform $G$ of $F$ is the distribution function of $X\big/Z$, where $X$ has law $F$ and $Z$, independent of $X$, satisfies $P(Z\le z)=z^\alpha$ on $[0,1]$. The index $\alpha$ is the power of the averaging kernel. It fixes how strongly the smoothing weights small values of $Z$. Equivalently, $\bG=1-G$ is the tail of the product $X\,Y$, where $Y=1\big/Z$ is Pareto$(\alpha)$ on $[1,\infty)$, that is $P(Y>y)=y^{-\alpha}$, so a smaller $\alpha$ means a heavier-tailed factor. Williamson \cite{Wil56} introduced the operation for multiply monotone functions. The Kendall convolution belongs to Urbanik's class of generalized convolutions \cite{Ken74,Urb64} and is the operation that turns this transform into a product; Jasiulis-Go\l dyn and Misiewicz \cite{JM17} made that role explicit. For the associated Kendall random walk, the renewal function $R$ has transform $1\big/\bG$. This identity is the foundation of the renewal theory of Jasiulis-Go\l dyn, Misiewicz, Naskr\k{e}t and Omey \cite{JMNO20} and of Cadena, Jasiulis-Go\l dyn and Omey \cite{CJO22}.

Every Blackwell-type law known for $R$ rests on regular variation of a tail or of a truncated moment, on a finite $\alpha$-th moment, or on membership of the $\Gamma$-class \cite{JMNO20,CJO22}. Those are sufficient conditions. Nothing says where they stop being necessary. Nothing covers a transform $\bG$ that merely oscillates between two power laws. And nothing excludes the hope that regular variation of $R$ alone is enough, which it is not (Example~\ref{ex:notenough}). Beyond regular variation, renewal results do exist for the ordinary renewal function when $F$ has a regularly log-periodic tail, in the semistable setting \cite{KT22}. They concern convolution powers of $F$ and not $R$, and we know of no counterpart for $R$.

To bridge this gap, we analyze the asymptotic behavior of $R$ without assuming regular variation. To this end, we reduce $R$ to a single function whose variation can be measured directly. Two truncated moments carry the argument: $H(x)=\int_{[0,x]}t^\alpha\,dF(t)$, with limit $m(\alpha)=H(\infty)\le\infty$, and $W(x)=\int_0^xt^{\alpha-1}\bF(t)\,dt$. Integration by parts gives $\bG(x)=\bF(x)+x^{-\alpha}H(x)=\alpha x^{-\alpha}W(x)$ \cite{OC23,CJO22}. We define $h(x)=1-\bF(x)\big/\bG(x)=x^{-\alpha}H(x)\big/\bG(x)\in[0,1)$, the index function of $F(x)$. Then
\[
R(x)=\frac{1+h(x)}{\bG(x)}\qquad\text{and}\qquad x\,\bG'(x)=-\alpha\,h(x)\,\bG(x),
\]
the first identity exact (Lemma~\ref{lem:Rrep}) and the second valid almost everywhere. A statement about $R$ becomes a statement about $h$. The transform $\bG$ is regularly varying exactly when $h$ converges (Proposition~\ref{prop:index}), and Matuszewska indices measure how far $h$ wanders when it does not: the indices of $\bG$ are $\alpha$ times the upper and lower logarithmic averages of $h$. No regular variation is needed to define them.

Distribution-free bounds valid for every $F$ form the foundation of our analysis, yielding both an elementary renewal theorem and a transfer of indices free of moment or regularity assumptions. A Tauberian equivalence then sharpens these bounds into an exact correspondence: $R$, the Williamson tail, and the truncated moment $W$ vary regularly together with matching indices, and the asymptotic rates extend up to the boundary of an infinite $\alpha$-th moment. Next, we establish our main result, a Blackwell renewal law, through a single criterion governing its necessary and sufficient window-mass condition. Complementarily, we prove that regular variation of $R$ alone does not imply the Blackwell law, providing a sharp negative result that rules out the most natural conjecture. Our local renewal law clarifies what persists once regular variation is removed: $R$ still admits a local exponent $\alpha h(x)$ that need not converge, and the additive form of the law holds if and only if $x\bigl(h(x+y) - h(x)\bigr) \to 0$. Blackwell laws under two notions of slow variation for $h$, in the Karamata and Zygmund senses, fall on opposite sides of this threshold, pinpointing where a well-adapted regularity condition on $h$ becomes indispensable.

The rest of the paper proceeds as follows. Section~\ref{sec:prelim} sets up the notation, derives preliminary identities, and obtains an exact representation of $R$. Sections~\ref{sec:tail} and~\ref{sec:moments} develop the two core technical ingredients behind our results. We then analyze the asymptotic behavior of $R$ in Section~\ref{sec:renewal} and establish our main Blackwell-type limit laws in Section~\ref{sec:blackwell}. Section~\ref{sec:discussion} closes with concluding remarks and broader implications.

\section{Preliminaries}\label{sec:prelim}

Throughout, $F(x)$ is a distribution function on $[0,\infty)$ with $F(0)=0$ and $\bF(x)=1-F(x)>0$ for all $x$, and $\alpha>0$ is fixed; and, $X$ has law $F(x)$ and $Y$ ($\geq1$), independent of $X$, is Pareto$(\alpha)$, so that $P(Y>y)=y^{-\alpha}$ for $y\ge1$; all limits are taken as $x\to\infty$ unless stated. We write $f\sim g$ when $f\big/g\to1$ and $a_+=\max(a,0)$. Tails are right-continuous.

\subsection{The transform and its identities}
Define
\[
H(x)=\int_{[0,x]} t^{\alpha}\,dF(t),\qquad W(x)=\int_0^x t^{\alpha-1}\bF(t)\,dt,\qquad G(x)=\int_{[0,x]}\Bigl(1-\bigl(t/x\bigr)^{\alpha}\Bigr)dF(t).
\]
Let $m(\alpha)=H(\infty)\le\infty$, $\bG(x)=1-G(x)$, $Q(x)=\bG(x)\big/\bF(x)$ and $h(x)=1-1\big/Q(x)$. $h(x)$ is called the index function of $F(x)$.

\begin{lemma}\label{lem:id}~
	For all $x>0$:
	\begin{enumerate}[label=(\alph*)]
		\item $\bG(x)$, $H(x)$ and $W(x)$ are linked by
		\[
		\bG(x)=\bF(x)+x^{-\alpha}H(x)=\alpha x^{-\alpha}W(x),\qquad H(x)=\alpha W(x)-x^{\alpha}\bF(x).
		\]
		\item $1\le Q(x)<\infty$ and $0\le h(x)<1$, with
		\[
		Q(x)=\alpha\int_0^1 s^{\alpha-1}\,\frac{\bF(xs)}{\bF(x)}\,ds,\qquad h(x)=\frac{x^{-\alpha}H(x)}{\bG(x)}.
		\]
		\item $\bG(x)$ is locally absolutely continuous, and
		\[
		x\,\bG'(x)=-\alpha\,h(x)\,\bG(x)\ \text{ a.e.},\qquad \bG(x)=\bG(x_0)\exp\Bigl(-\alpha\int_{x_0}^{x}h(t)\,\frac{dt}{t}\Bigr).
		\]
		\item $x^\alpha\bF(x)=\alpha W(x)(1-h(x))$ and $H(x)=\alpha W(x)h(x)$.
	\end{enumerate}
\end{lemma}
\begin{proof}
	(a). It is proved in \cite{OC23}. The formula for $H(x)$ is their identity (2.1), and the two expressions for $\bG(x)$ are Proposition~2.2(iii) and (iv) there.
	
	(b). $Q(x)<\infty$ because $\bF(x)>0$, and $Q(x)\ge1$ because $H(x)\ge0$ in (a). Substituting $t=xs$ in $W(x)$ gives 
	\[W(x)=x^\alpha\int_0^1s^{\alpha-1}\bF(xs)\,ds,\]
	so $Q(x)=\bG(x)\big/\bF(x)=\alpha x^{-\alpha}W(x)\big/\bF(x)$ takes the stated integral form. Next, we have, by (a),
	\[h(x)=1-\frac{1}{Q(x)}=\frac{\bG(x)-\bF(x)}{\bG(x)}=\frac{x^{-\alpha}H(x)}{\bG(x)},\] and $0\le h(x)<1$ follows from $1\le Q(x)<\infty$.
	
	(c). $W(x)$ is locally absolutely continuous with $W'(x)=x^{\alpha-1}\bF(x)$ a.e., hence so is $\bG(x)=\alpha x^{-\alpha}W(x)$. Differentiating gives $x\bG'(x)=\alpha(\bF(x)-\bG(x))$ a.e., which is the identity of \cite[Proposition~2.2(ii)]{OC23} written for the tail $\bG(x)$. By (b), $\bF(x)-\bG(x)=h\bG(x)$, so $x\bG'(x)=\alpha h(x)\bG(x)$. Dividing by $\bG(x)>0$ and integrating from $x_0$ to $x$ gives the exponential formula.
	
	(d). By (b), $x^\alpha\bF(x)=x^\alpha(1-h(x))\bG(x)=\alpha W(x)(1-h(x))$, and then $H(x)=\alpha W(x)-x^\alpha\bF(x)=\alpha W(x)h(x)$ by (a).
\end{proof}

\begin{remark}\label{rem:h}
	Because $Y \ge 1$, we have $\{X > x\} \subset \{XY > x\}$, so that
	\[
	P(X > x,\, XY > x) = P(X > x) = \bF(x),
	\]
	and, by independence of $X$ and $Y$ (with $P(Y > t) = t^{-\alpha}$ for $t \ge 1$),
	\begin{align*}
		P(X \le x,\, XY > x) &= P(X \le x,\, Y > x/X) \\
		&= E\bigl[(X/x)^\alpha \mathbf{1}_{\{X \le x\}}\bigr] = x^{-\alpha} H(x).
	\end{align*}
	Combining these two probabilities and applying Lemma~\ref{lem:id}(a) yields
	\[
	P(XY > x) = \bF(x) + x^{-\alpha} H(x) = \bG(x).
	\]
	Consequently, by Lemma~\ref{lem:id}(b), we obtain
	\[
	P(X \le x \mid XY > x) = \frac{P(X \le x,\, XY > x)}{P(XY > x)} = \frac{x^{-\alpha} H(x)}{\bG(x)} = h(x).
	\]
\end{remark}

\subsection{The Kendall renewal function and its exact representation}
\label{TheKendallrenewalfunctionanditsexactrepresentation}

The Kendall convolution $\boxtimes$ is defined through $G_{F\boxtimes F'}=G_F\, G_{F'}$ \cite{Ken74,Urb64,JM17}. Write $F^{\boxtimes n}$ for the $n$-th power, $F^{\boxtimes0}=\delta_0$, and $R(x)=\sum_{n\ge0}F^{\boxtimes n}(x)$ for the renewal function, taken right-continuous. The map $B\mapsto G_B(x)=\int(1-(t/x)^\alpha)\,dB(t)$ is linear, so $G_R=\sum G^n=1\big/\bG$ \cite{JMNO20,CJO22}.

\begin{lemma}\label{lem:Rrep}
	For every $F(x)$ and every $x>0$,
	\[
	R(x)=\frac{1+h(x)}{\bG(x)}=\frac{(1+h(x))\,x^{\alpha}}{\alpha\,W(x)},\qquad \bF(x)\,R(x)=1-h(x)^{2}.
	\]
	In particular, $x^\alpha\big/(\alpha W(x))\le R(x)<2x^\alpha\big/(\alpha W(x))$.
\end{lemma}
\begin{proof}
	The equation follows from the equation (2.2) of \cite{CJO22}, rewritten with $1+h(x)=2-1\big/Q(x)$. The other forms follow from $\bG(x)=\alpha x^{-\alpha}W(x)$ and $\bF(x)=(1-h(x))\bG(x)$, noting that $1+h(x)$ lies in $[1,2)$.
\end{proof}

\subsection{Matuszewska indices, decay indices and growth indices}
Let $f(x)$ be a positive measurable function. $f(x)$ is {regularly varying} with index $\theta\in\mathbb R$, written $f\in\RV_\theta$, if $f(\lambda x)\big/f(x)\to\lambda^\theta$ for all $\lambda>0$ \cite{BGT87}. It is {O-regularly varying} if $0<\liminf_xf(\lambda x)\big/f(x)\le\limsup_xf(\lambda x)\big/f(x)<\infty$ for all $\lambda>0$ \cite[\S2.0]{BGT87}. For a nonincreasing $f(x)$, $f(x)$ is {dominatedly varying}, written $f(x)\in\mathcal D$, if $\limsup_xf(x/2)\big/f(x)<\infty$, and {consistently varying}, written $f(x)\in\mathcal C$, if $\lim_{y\uparrow1}\limsup_xf(xy)\big/f(x)=1$; both are stated in this form in \cite{PSL23}, where the class of consistently varying tails is said to have been introduced in \cite{Cli94,CS94}. In \cite[Definition~3.1(iii),(iv)]{CS94} the same two classes appear as intermediate regularly varying and dominated varying tails, with the first written as the equivalent expression $\lim_{\lambda\downarrow1}\liminf_tf(\lambda t)\big/f(t)=1$.

Let $\underline\mu(f)$ and $\overline\mu(f)$ denote the lower and upper Matuszewska indices that \cite[\S2.1]{BGT87} call $\alpha(f)$ and $\beta(f)$, which are defined as follows.

\begin{definition}[Matuszewska Indices]\label{def:decay}
	For a positive measurable function $f(x)$,
	\begin{align*}
		\overline\mu(f)&=\inf\{p\in\mathbb R:\ \exists\,C\ge1,\ A:\ f(\lambda x)\le C\lambda^{p}f(x)\ \ \forall x\ge A,\ \lambda\ge1\},\\
		\underline\mu(f)&=\sup\{p\in\mathbb R:\ \exists\,C\ge1,\ A:\ f(\lambda x)\ge C^{-1}\lambda^{p}f(x)\ \ \forall x\ge A,\ \lambda\ge1\}.
	\end{align*}
\end{definition}
They are the sharpest exponents for which a Potter-type power bound holds. For functions that are monotone beyond some point, we allow these indices to take two names and two signs as follows.

\begin{definition}[Decay and Growth Indices]\label{def:index}~
	\begin{enumerate}[label=(\alph*)]
		\item Let $f(x)$ be a positive function that is nonincreasing on $[x_0,\infty)$ for some $x_0>0$. Its {decay indices} are $\rho^+(f)=-\underline\mu(f)$ and $\rho^-(f)=-\overline\mu(f)$.
		\item Let $f(x)$ be a positive function that is nondecreasing on $[x_0,\infty)$ for some $x_0>0$. Its {growth indices} are $\kappa^-(f)=\underline\mu(f)$ and $\kappa^+(f)=\overline\mu(f)$, with no change of sign.
	\end{enumerate}
\end{definition}
Read $\rho^+$ as the fastest decay rate that $f(x)$ displays and $\rho^-$ as the slowest, and likewise $\kappa^-$ and $\kappa^+$ as the slowest and the fastest growth rate, respectively.

\begin{proposition}\label{prop:idxrange}~
	\begin{enumerate}[label=(\alph*)]
		\item If $f(x)$ is as in Definition~\ref{def:index}(a), then $0\le\rho^-(f)\le\rho^+(f)\le\infty$.
		\item If $f(x)$ is as in Definition~\ref{def:index}(b), then $0\le\kappa^-(f)\le\kappa^+(f)\le\infty$. Moreover $\kappa^+(f)<\infty$ if and only if $f(2x)\le Cf(x)$ for all $x\ge A$, for some constants $C<\infty$ and $A$, and then $\kappa^+(f)\le\log_2C$; in that case both growth indices are finite.
		\item If $f(x)\in\RV_\theta$ is as in Definition~\ref{def:index}(a), then $\rho^+(f)=\rho^-(f)=-\theta$; if $f(x)\in\RV_\theta$ is as in Definition~\ref{def:index}(b), then $\kappa^-(f)=\kappa^+(f)=\theta$.
	\end{enumerate}
\end{proposition}
\begin{proof}
	(b). Because clearly $0\leq\underline\mu(f)\leq\overline\mu(f)\leq\infty$, the first claim of (b) follows. Suppose $f(2x)\le Cf(x)$ for $x\ge A$. For $1<\lambda\le2^k$ and $x\ge\max(x_0,A)$, $f(\lambda x)\le C^kf(x)$ by iteration, and with $k=\lceil\log_2\lambda\rceil<\log_2\lambda+1$ this is at most $C\lambda^{\log_2C}f(x)$. Hence $\overline\mu(f)\le\log_2C$. Conversely, if $\kappa^+(f)=\overline\mu(f)<\infty$, pick up $p$ in the set defining $\overline\mu(f)$; then $f(2x)\le C2^pf(x)$ for large $x$. This concludes the proof of (b).
	
	(a). Consider $1\big/f(x)$, i.e. this function is nondecreasing on $[x_0,\infty)$. By (b), $0\leq\underline\mu(1/f)\leq\overline\mu(1/f)\leq\infty$; this gives $0\leq-\underline\mu(f)\leq-\overline\mu(f)\leq\infty$, i.e. $0\leq\rho^-(f)\leq\rho^+(f)\leq\infty$.
	
	(c). $\underline\mu(f)=\overline\mu(f)=\theta$ follows from Potter's theorem \cite[\S1.5]{BGT87}; the sign convention then gives the claim.
\end{proof}

For a monotone $f(x)$ and $y>1$, we define $L_f(y)=\liminf_x f(xy)\big/f(x)$ and $U_f(y)=\limsup_x f(xy)\big/f(x)$. Both are monotone in $y$. 

The next lemma records the logarithmic description of the indices from \cite[\S2.1]{BGT87}. To establish this, we first extend to monotone functions the lemma known traditionally as Fekete's lemma \cite{Fek23}, that referes to a sequence $(a_n)$ with $a_{n+m}\ge a_n+a_m$ that gives $a_n\big/n\to\sup a_n\big/n$. Fekete does not state this lemma, but he proves \cite[Satz~II]{Fek23} runs the same argument for the sequence of roots of the Chebyshev norms of a plane set, writing $nk+l$ as $k$ blocks of length $n$ plus a remainder. The general statement for sequences is \cite[Part~I, Problem~98]{PS72}, which Hille cites before his theorem for finite measurable subadditive functions \cite[Theorem~6.6.1]{Hil48}. This lemma follows.

\begin{lemma}[Fekete's lemma for monotone functions]\label{lem:fekete}
	Let $g,k:(0,\infty)\to\mathbb R$ be monotone.
	\begin{enumerate}[label=(\alph*)]
		\item If $g(s_1+s_2)\ge g(s_1)+g(s_2)$ for all $s_1,s_2>0$, then $\displaystyle\lim_{s\to\infty}\frac{g(s)}{s}=\sup_{s>0}\frac{g(s)}{s}\in(-\infty,\infty]$.
		\item If $k(s_1+s_2)\le k(s_1)+k(s_2)$ for all $s_1,s_2>0$, then $\displaystyle\lim_{s\to\infty}\frac{k(s)}{s}=\inf_{s>0}\frac{k(s)}{s}\in[-\infty,\infty)$.
	\end{enumerate}
\end{lemma}
(b) is a theorem of Hille \cite[Theorem~6.6.1]{Hil48} for finite measurable subadditive functions, and monotone functions are measurable.

\begin{lemma}\label{lem:potter}
	Let $f(x)$ be positive and monotone; if $f(x)$ is nondecreasing, assume also that $U_f(y)<\infty$ for $y>1$.
	\begin{enumerate}[label=(\alph*)]
		\item We have
		\[\lim_{y\to\infty}\frac{\log L_f(y)}{\log y} = \underline\mu(f) \qquad\text{and}\qquad \lim_{y\to\infty}\frac{\log U_f(y)}{\log y} = \overline\mu(f),\]
		where $\underline\mu(f),\overline\mu(f)\in[-\infty,\infty]$. Hence, for nonincreasing $f(x)$,
		\[
		\rho^{+}(f)=\lim_{y\to\infty}\frac{-\log L_f(y)}{\log y},\qquad \rho^{-}(f)=\lim_{y\to\infty}\frac{-\log U_f(y)}{\log y},
		\]
		with $-\log0=\infty$, while for nondecreasing $f(x)$
		\[
		\kappa^{-}(f)=\lim_{y\to\infty}\frac{\log L_f(y)}{\log y},\qquad \kappa^{+}(f)=\lim_{y\to\infty}\frac{\log U_f(y)}{\log y}.
		\]
		If $f_1(x)\big/f_2(x)$ is bounded away from $0$ and $\infty$, then $f_1(x)$ and $f_2(x)$ have the same indices.
		\item A nonincreasing $f(x)$ is dominatedly varying if and only if $\rho^+(f)<\infty$.
		\item (Potter-type bounds) If $f(x)$ is nonincreasing and $\rho^+(f)<p$, there are $C\ge1$ and $A$ such that $f(xy)\ge C^{-1}y^{-p}f(x)$ for all $x\ge A$ and $y\ge1$. If $\rho^-(f)>p$, there are $C$ and $A$ such that $f(xy)\le Cy^{-p}f(x)$ for all $x\ge A$ and $y\ge1$.
	\end{enumerate}
\end{lemma}
\begin{proof}
	(a). In the notation of \cite[\S2.0]{BGT87}, $L_f = f_*$ and $U_f = f^*$, while the upper and lower Matuszewska indices are denoted by $\alpha(f) = \overline{\mu}(f)$ and $\beta(f) = \underline{\mu}(f)$, respectively. Following \cite[\S2.0]{BGT87}, define$$\Psi(\lambda) = \limsup_{x\to\infty} \sup_{1 \le t \le \lambda} \frac{f(tx)}{f(x)} \qquad\text{and}\qquad \Psi_-(\lambda) = \Psi(\lambda, 1/f).$$
	By \cite[Theorem~2.1.5]{BGT87}, if either $\Psi(\lambda) < \infty$ or $\Psi_-(\lambda) < \infty$ for some $\lambda > 1$, then the limit $\lim_{\lambda\to\infty} \log f^*(\lambda)\big/\log\lambda$ exists in $[-\infty,\infty]$, coincides with $\inf_{\lambda>1} \log f^*(\lambda)\big/\log\lambda$, and equals the upper Matuszewska index $\overline{\mu}(f)$. In particular, when $f(x)$ is monotone, either $\Psi(\lambda) \le 1$ (if $f(x)$ is nonincreasing) or $\Psi_-(\lambda) \le 1$ (if $f(x)$ is nondecreasing, so that $1\big/f(x)$ is nonincreasing), which establishes the claim for $U_f$ and $\overline{\mu}(f)$. Applying \cite[Theorem~2.1.5]{BGT87} to $1\big/f(x)$ yields \cite[Corollary~2.1.6]{BGT87} for $L_f = f_*$ and the lower Matuszewska index $\underline{\mu}(f) = \beta(f)$ via the identities $(1/f)^* = 1\big/f_*$ and $\beta(f) = -\alpha(1/f)$. Consequently, $\lim_{\lambda\to\infty} \log L_f(\lambda)/\log\lambda$ exists in $[-\infty,\infty]$ and equals $\sup_{\lambda>1} \log L_f(\lambda)\big/\log\lambda$, where the degenerate case $L_f \equiv 0$ (yielding a limit of $-\infty$) is accommodated under the convention $-\log 0 = \infty$. Finally, if $f_1(x)/f_2(x)$ is bounded away from $0$ and $\infty$, the ratios $f_1(xy)\big/f_1(x)$ and $f_2(xy)\big/f_2(x)$ differ only by bounded multiplicative factors, whose logarithms vanish upon division by $\log y$ as $y \to \infty$.
	
	(b). Dominated variation means that $L_f(2) > 0$, equivalently $\underline{\mu}(f) > -\infty$. In the terminology of \cite[p.~71]{BGT87}, this corresponds to the class of functions of bounded decrease, characterized by $\beta(f) > -\infty$, which by \cite[Theorem~2.1.7(i)]{BGT87} is equivalent to $\Psi_-(f) < \infty$.
	
	(c). By the definition of the supremum, there exists $p' > -p$ in the set defining $\underline{\mu}(f) = -\rho^+(f)$ such that
	$$ f(\lambda x) \ge C^{-1}\lambda^{p'} f(x) \ge C^{-1}\lambda^{-p} f(x) \quad \text{for all } \lambda \ge 1 \text{ (and sufficiently large } x\text{)}. $$
	The upper bound follows symmetrically by choosing $p' < -p$ in the set defining $\overline{\mu}(f) = -\rho^-(f)$.
\end{proof}

\subsection{The transform regularizes}
\begin{proposition}\label{prop:reg}
	For all $F(x)$, $x>0$ and $y\ge1$,
	\[
	y^{-\alpha}\,\bG(x)\ \le\ \bG(xy)\ \le\ \bG(x).
	\]
	Consequently $\bG$ is consistently varying; it is dominatedly varying; and $\rho^+(\bG)\le\alpha$.
\end{proposition}
\begin{proof}
	Since $\bG(x)$ is a tail function, it is nonincreasing, whereas $x^\alpha\bG(x) = \alpha W(x)$ is nondecreasing; together, these yield the two inequalities for $y \ge 1$. For $0 < y < 1$, applying the first inequality at $xy$ with multiplier $1\big/y > 1$ gives $\bG(xy) \le y^{-\alpha}\bG(x)$, while $\bG(xy) \ge \bG(x)$ holds immediately by monotonicity. Letting $y \uparrow 1$ establishes consistent variation, and the bound $L_{\bG}(y) \ge y^{-\alpha}$ (for $y \ge 1$) implies $\rho^+(\bG) \le \alpha$.
\end{proof}
The transform thus erases any irregularity tolerated by consistent variation. Section~\ref{sec:tail} determines precisely how far the memory of $\bF(x)$ extends.

\section{Tool I: Transfer of decay indices between $\bF$ and $\bG$}\label{sec:tail}

In this section, we establish the tail-index transfer estimates required for the renewal theorems of Sections~\ref{sec:renewal} and~\ref{sec:blackwell}, tracing how the decay indices of $\bF(x)$ propagate first to $\bG(x)$ and then, via $R(x) = (1+h(x))\big/\bG(x)$, to $R(x)$. Whether the transform preserves this asymptotic behavior is governed by the ratio $Q(x) = \bG(x)\big/\bF(x)$, which remains bounded if and only if $\bF(x)$ decays no faster than $x^{-\alpha}$ (i.e., has a sufficiently heavy tail relative to $x^{-\alpha}$).

\begin{theorem}\label{thm:heavy}
	The following are equivalent:
	\begin{enumerate}[label=(\alph*)]
		\item $\rho^+(\bF)<\alpha$.
		\item $\limsup Q(x)<\infty$.
		\item $\rho^+(\bG)<\alpha$.
		\item $\limsup H(x)\big/(x^\alpha\bF(x))<\infty$.
	\end{enumerate}
	When they hold, $\rho^\pm(\bG)=\rho^\pm(\bF)$, $x^\alpha\bF(x)\to\infty$ and $m(\alpha)=\infty$. When $\rho^+(\bF)\ge\alpha$, $\limsup Q(x)=\infty$ and $\rho^+(\bG)=\alpha$.
\end{theorem}
\begin{proof}
	(b)$\Leftrightarrow$(d) is Lemma~\ref{lem:id}(a), since $H(x)\big/(x^\alpha\bF(x))=Q(x)-1$.
	
	(a)$\Rightarrow$(b). Under (a), $\bF(x)$ is dominatedly varying by Lemma~\ref{lem:potter}(b), and a Pareto$(\alpha)$ variable $Y$ has $E[Y^{\rho^+(\bF)+\epsilon}]<\infty$ for $0<\epsilon<\alpha-\rho^+(\bF)$. Take $X\sim F(x)$ independent of $Y$, so that the tail of $X\,Y$ is $\bG$. Then \cite[Theorem~3.3(iv)]{CS94} gives $\limsup\bG(x)\big/\bF(x)\le E[U_{\bF}(1/Y)]<\infty$. For the last two of three claims fix $p\in(\rho^+(\bF),\alpha)$. Lemma~\ref{lem:potter}(c) gives $\bF(x)\ge C^{-1}\bF(A)(A/x)^p$ for $x\ge A$, so $x^\alpha\bF(x)\to\infty$, and $m(\alpha)\ge x^\alpha\bF(x)$ by Markov's inequality.
	
	(b)$\Rightarrow$(a) and (b)$\Rightarrow$(c). Suppose $Q(x)\le K$ for $x\ge x_0$ and a given $K$, and set $q=\alpha(1-1\big/K)<\alpha$. Then $h\le1-1\big/K$, so Lemma~\ref{lem:id}(c) gives $(\log\bG(x))'\ge-q\big/x$ and $\bG(xy)\ge y^{-q}\bG(x)$. Since $\bG(x)\ge\bF(x)$ and $Q(x)\le K$, $\bF(xy)\ge\bG(xy)\big/K\ge K^{-1}y^{-q}\bG(x)\ge K^{-1}y^{-q}\bF(x)$. Hence both $\rho^+(\bF)$ and $\rho^+(\bG)$ are at most $q$.
	
	(c)$\Rightarrow$(b). Take $p\in(\rho^+(\bG),\alpha)$. By Lemma~\ref{lem:potter}(c), $W(xy)\big/W(x)=y^\alpha\bG(xy)\big/\bG(x)\ge C^{-1}y^{\alpha-p}$, so some $y_0$ gives $W(y_0x)\ge2W(x)$. Because $\bF(x)$ is nonincreasing, $W(y_0x)-W(x)\le\bF(x)(y_0x)^\alpha\big/\alpha$, while the left side is at least $W(y_0x)/2$. Hence $\bG(y_0x)=\alpha(y_0x)^{-\alpha}W(y_0x)\le2\bF(x)$, and $\bG(y_0x)\ge C^{-1}y_0^{-p}\bG(x)$ gives $Q(x)\le2Cy_0^p$.
	
	For the final claims: when $Q(x)\le K$, $\bG(xy)\big/\bG(x)=[\bF(xy)/\bF(x)]\cdot[Q(xy)/Q(x)]$ with the last factor in $[1/K,K]$, so the indices agree by Lemma~\ref{lem:potter}(a). If $\rho^+(\bF)\ge\alpha$, then (b) fails, and (c) fails with $\rho^+(\bG)\le\alpha$ by Proposition~\ref{prop:reg}, so $\rho^+(\bG)=\alpha$.
\end{proof}

Without regularity, $Q(x)$ still has computable limits. For $s\in(0,1)$ the one-sided oscillations of $\bF(x)$ at scale $1\big/s$ control the integrand of Lemma~\ref{lem:id}(b), and we set
\[
\Lambda^{+}=\alpha\int_0^1\frac{s^{\alpha-1}}{L_{\bF}(1/s)}\,ds,\qquad \Lambda^{-}=\alpha\int_0^1\frac{s^{\alpha-1}}{U_{\bF}(1/s)}\,ds,
\]
with $1\big/0=\infty$.

\begin{theorem}\label{thm:const}~
	\begin{enumerate}[label=(\alph*)]
		\item If $\rho^+(\bF)<\alpha$, then $\alpha\big/(\alpha-\rho^+(\bF))\le\limsup Q(x)\le\Lambda^+<\infty$.
		\item $\liminf Q(x)\ge\Lambda^-\ge1$, and $\Lambda^-=\infty$, hence $Q(x)\to\infty$, if $\rho^-(\bF)>\alpha$.
		\item If $\bF(x)\in\RV_{-\eta}$ with $0\le\eta<\alpha$, then $Q(x)\to\alpha\big/(\alpha-\eta)$. Equivalently $\bG(x)\sim\alpha\bF(x)\big/(\alpha-\eta)$ and $H(x)\sim\eta\,x^\alpha\bF(x)\big/(\alpha-\eta)$.
	\end{enumerate}
\end{theorem}
\begin{proof}
	(a). For the lower bound let $\kappa=\limsup_x Q(x)$ and $K>\kappa$. Step (b)$\Rightarrow$(a) in the proof of Theorem~\ref{thm:heavy} gives $\rho^+(\bF)\le\alpha(1-1/K)$; letting $K\downarrow\kappa$ yields $\kappa\ge\alpha\big/(\alpha-\rho^+)$. The upper bound is \cite[Theorem~3.3(iv)]{CS94} for $X$ following $F(x)$ and a Pareto$(\alpha)$ variable $Y$, whose hypotheses hold as in the proof of Theorem~\ref{thm:heavy}. In their notation $F^*(1/y)=1\big/L_{\bF}(y)$, so with the density $\alpha y^{-\alpha-1}$ of $Y$ and $s=1/y$,
	\[
	E\bigl[F^*(1/Y)\bigr]=\alpha\int_1^\infty\frac{y^{-\alpha-1}}{L_{\bF}(y)}\,dy=\Lambda^+ .
	\]
	For any $p\in(\rho^+(\bF),\alpha)$, Lemma~\ref{lem:potter}(c) yields a constant $C>0$ such that $1\big/L_{\bF}(y)\le Cy^{p}$ for all $y\ge 1$. Consequently,\[\Lambda^+ \le C\alpha\int_1^\infty y^{p-\alpha-1}\,dy < \infty,\]since $p-\alpha-1<-1$, which establishes that $\Lambda^+$ is finite.
	
	(b). Fatou's lemma gives $\liminf_x Q(x)\ge\Lambda^-$ for every $F(x)$, because $\liminf_x\bF(xs)\big/\bF(x)=1\big/U_{\bF}(1/s)$.
	Since $\bF(x)$ is nonincreasing, $U_{\bF}(y)\le1$, so $1\big/U_{\bF}(1/s)\geq1$ and, then, $\Lambda^-\ge\alpha\int_0^1s^{\alpha-1}ds=1$. If $\rho^-(\bF)>\alpha$, choose $p\in(\alpha,\rho^-(\bF))$; Lemma~\ref{lem:potter}(c) gives $U_{\bF}(y)\le Cy^{-p}$, so $1\big/U_{\bF}(1/s)\ge C^{-1}s^{-p}$ and the integral defining $\Lambda^-$ diverges.
	
	(c).
	Since $L_{\bF}(y)=U_{\bF}(y)=y^{-\eta}$, (a) and (b) give $\Lambda^+=\Lambda^-=\alpha\big/(\alpha-\eta)$. The statement for $H(x)$ follows from $H(x)=x^\alpha\bF(x)(Q(x)-1)$.
\end{proof}

\begin{examples}\label{sec3:ex}
	By Proposition~\ref{prop:reg}, $\bG$ is consistently and dominatedly varying for all $F(x)$, so the class membership of $\bG(x)$ reveals nothing about that of $\bF(x)$. The following examples show the limits of the transfer: the condition $\rho^+(\bF)<\alpha$ cannot be dropped, and a bounded ratio $Q$ need not converge.
	\begin{enumerate}
		\item The strict inequality in Theorem~\ref{thm:heavy}(c) is indispensable. Take $\bF(x) = e^{-x}$. Then $\bF(x/2)\big/\bF(x) = e^{x/2} \to \infty$, so $\bF(x) \notin \mathcal{D}$ and $\rho^+(\bF) = \infty$. However, $W(\infty) = \Gamma(\alpha)$, which gives $\bG(x) \sim \Gamma(\alpha+1)x^{-\alpha} \in \RV_{-\alpha}$ and hence $\rho^+(\bG) = \alpha$. In this case, $Q(x) \sim \Gamma(\alpha+1)x^{-\alpha}e^x$ is unbounded, and here $\bF(x)\notin\mathcal D$ while its transform satisfies $\bG(x)\in\mathcal D$, with $\rho^+(\bG)$ equal to the boundary value $\alpha$.
		
		\item 
		Set $\alpha = 2$ and $\bF(x) = \frac{1}{2}x^{-1}(2 + \sin\log x)$ for $x \ge 1$ (with $\bF(x) = 1$ on $[0,1)$). This defines a valid tail function: writing $v = \log x$, we have \[\frac{d}{dv}[e^{-v}(2+\sin v)] = e^{-v}(\cos v - \sin v - 2) < 0,\] since $\max\limits_v \dfrac{\cos v}{2+\sin v} < 1$. Because the periodic factor is bounded away from $0$ and $\infty$, $\bF(x)$ exhibits log-periodic decay with $\rho^+(\bF) = \rho^-(\bF) = 1$, yet fails to be regularly varying. Setting $v = \log x$, Lemma~\ref{lem:id}(b) yields
		\[Q(x) = 2\int_0^1 \frac{2 + \sin(v + \log s)}{2 + \sin v}\,ds + O(x^{-1}) = \frac{4 + \sin v - \cos v}{2 + \sin v} + o(1).\]
		The leading term is $2\pi$-periodic in $v$, with critical points satisfying $\cos v - \sin v = 1\big/2$. Evaluating at these extrema gives
		\[ \limsup_x Q(x) = \frac{7 + \sqrt{7}}{3}, \qquad \liminf_x Q(x) = \frac{7 - \sqrt{7}}{3}. \]
		Consequently, $Q(x)$ has no limit as $x \to \infty$ and $\bG(x)$ is not regularly varying, even though $\rho^\pm(\bG) = \rho^\pm(\bF) = 1$ in accordance with Theorem~\ref{thm:heavy}. Moreover, the lower bound $\alpha\big/(\alpha - \rho^+) = 2$ from Theorem~\ref{thm:const}(a) holds with strict slack.
	\end{enumerate}
	
\end{examples}

\section{Tool II: Lower truncated moments}\label{sec:moments}

Because $R(x)=(1+h(x))\big/\bG(x)$ and $\bG(x)=\alpha x^{-\alpha}W(x)$, the function $W(x)$ governs $R(x)$ directly, and $H(x)$ enters through $h(x)=H(x)\big/(\alpha W(x))$. Section~\ref{sec:renewal} uses the growth indices below to read the indices of $R(x)$, and Section~\ref{sec:blackwell} uses Theorem~\ref{thm:Wrv} to identify regular variation of $h(x)$. $W(x)$ and $H(x)$ are nondecreasing, so they have no tails, and indices of growth take the place of indices of decay.

\begin{proposition}\label{prop:Wgrowth}~
	\begin{enumerate}[label=(\alph*)]
		\item $1\le W(xy)\big/W(x)\le y^\alpha$ for $y\ge1$. Hence $0\le\kappa^-(W)\le\kappa^+(W)\le\alpha$, and $W(x)$ is O-regularly varying for all $F(x)$.
		\item $\kappa^-(W)=\alpha-\rho^+(\bG)$ and $\kappa^+(W)=\alpha-\rho^-(\bG)$.
	\end{enumerate}
\end{proposition}
\begin{proof}
	(a). Because $W(x)$ is nondecreasing and $\bG(x)$ is nonincreasing, Lemma~\ref{lem:id}(a) implies that for all $y \ge 1$ and sufficiently large $x$,\[1 \le \frac{W(xy)}{W(x)} = y^{\alpha}\frac{\bG(xy)}{\bG(x)} \le y^{\alpha}.\]Taking the $\liminf$ and $\limsup$ as $x \to \infty$ gives $1 \le L_W(y) \le U_W(y) \le y^{\alpha}$ for $y \ge 1$. Taking logarithms, dividing by $\log y$, and passing to the limit as $y \to \infty$, we obtain $0 \le \kappa^-(W) \le \kappa^+(W) \le \alpha$. Furthermore, substituting $\lambda = 1\big/y$ into the bounds above yields $W(\lambda x)\big/W(x) \in [\lambda^{\alpha}, 1]$ for $\lambda \in (0, 1]$. Hence, $\liminf_x W(\lambda x)\big/W(x)$ and $\limsup_x W(\lambda x)\big/W(x)$ belong to $(0, \infty)$ for all $\lambda > 0$, proving that $W(x)$ is O-regularly varying.
	
	(b). $W(xy)\big/W(x)=y^\alpha\bG(xy)\big/\bG(x)$, so $L_W(y)=y^\alpha L_{\bG}(y)$ and $U_W(y)=y^\alpha U_{\bG}(y)$. Hence, as in (a), taking logarithms, dividing by $\log y$, and passing to the limit as $y \to \infty$, the statement is obtained.
\end{proof}
Class membership therefore carries no information about $W(x)$, just as it carried none about $\bG(x)$. The indices do.

\begin{lemma}\label{lem:sandwich}
	For $x>0$ and $y>1$,
	\[
	\frac{\alpha\,\bigl(W(xy)-W(x)\bigr)}{y^{\alpha}-1}\ \le\ x^{\alpha}\bF(x)\ \le\ \frac{\alpha\,\bigl(W(x)-W(x/y)\bigr)}{1-y^{-\alpha}} .
	\]
\end{lemma}
\begin{proof}
	For $z>1$ and $\bF(x)$ nonincreasing, $\alpha^{-1}\bF(zx)x^\alpha(z^\alpha-1)\le W(zx)-W(x)\le\alpha^{-1}\bF(x)x^\alpha(z^\alpha-1)$; this pair of bounds is displayed in the proof of \cite[Lemma~3.2]{OC23}. The right bound with $z=y$ is the left inequality of the lemma. The left bound with $z=y$, applied at $x\big/y$, is the right inequality.
\end{proof}

\begin{corollary}\label{cor:Q}~
	\begin{enumerate}[label=(\alph*)]
		\item If $L_W(y)>1$ for some $y$, then $\limsup_x Q(x)\le(y^\alpha-1)\big/(L_W(y)-1)$. 
		\item For all $y>1$, $\liminf_x Q(x)\ge(1-y^{-\alpha})\big/(1-1/U_W(y))$.
	\end{enumerate}
\end{corollary}
\begin{proof}
	Recall $Q(x)=\alpha W(x)\big/(x^\alpha\bF(x))$. The left inequality of Lemma~\ref{lem:sandwich} gives $Q(x)\le(y^\alpha-1)\big/(W(xy)/W(x)-1)$. The right one gives $Q(x)\ge(1-y^{-\alpha})\big/(1-W(x/y)/W(x))$. (a) and (b) follow because $\liminf_x W(x/y)\big/W(x)=1\big/U_W(y)$.
\end{proof}

\begin{theorem}\label{thm:Windex}~
	\begin{enumerate}[label=(\alph*)]
		\item $\kappa^-(W)=(\alpha-\rho^+(\bF))_+$.
		\item $\kappa^+(W)\le(\alpha-\rho^-(\bF))_+$, with equality if $\rho^+(\bF)<\alpha$ or if $\rho^-(\bF)\ge\alpha$.
	\end{enumerate}
\end{theorem}
\begin{proof}
	(a). Suppose $\rho^+(\bF)<\alpha$. By Theorem~\ref{thm:heavy}, $1\le Q(x)\le K$ for $x\geq x_0$ and some $K$, and $\bG(xy)\big/\bG(x)=[\bF(xy)\big/\bF(x)]\cdot[Q(xy)\big/Q(x)]$ with the last factor in $[1/K,K]$. So $\rho^+(\bG)=\rho^+(\bF)$, and Proposition~\ref{prop:Wgrowth}(b) gives $\kappa^-(W)=\alpha-\rho^+(\bF)$. If $\rho^+(\bF)\ge\alpha$, Theorem~\ref{thm:heavy} gives $\rho^+(\bG)=\alpha$, so $\kappa^-(W)=0$.
	
	(b). If $\rho^-(\bF)=0$ the claim is Proposition~\ref{prop:Wgrowth}(a). Otherwise fix $0<r<\min(\rho^-(\bF),\alpha)$. Lemma~\ref{lem:potter}(c) gives $\bF(xs)\le Cs^{-r}\bF(x)$ for $x\ge A$ and $s\ge1$, hence
	\[
	W(xy)-W(x)=x^{\alpha}\int_1^y s^{\alpha-1}\bF(xs)\,ds\ \le\ C\,x^{\alpha}\bF(x)\,\frac{y^{\alpha-r}}{\alpha-r}.
	\]
	Since $x^\alpha\bF(x)\le\alpha W(x)$, this gives $W(xy)\big/W(x)\le C'y^{\alpha-r}$ for a constant $C'$, so $\kappa^+(W)\le\alpha-r$. Let $r$ increase. If $\rho^+(\bF)<\alpha$, the bounded ratio $Q(x)$ gives $\rho^-(\bG)=\rho^-(\bF)$ and Proposition~\ref{prop:Wgrowth}(b) finishes. If $\rho^-(\bF)\ge\alpha$, the right side is $0$ and $\kappa^+(W)\ge\kappa^-(W)\ge0$.
\end{proof}
Theorem~\ref{thm:Windex}(a) is exact with no gap. $W(x)$ grows like a power precisely when $\bF(x)$ cannot decay as fast as $x^{-\alpha}$, and the power is the complement of the fastest decay rate. Theorem~\ref{thm:Windex}(b) is an inequality in general, and Example~\ref{ex:strict} shows that it can be strict.

\begin{proposition}\label{prop:H}
	If $\liminf_x Q(x)>1$, then $H(x)\asymp W(x)$ and $\kappa^\pm(H)=\kappa^\pm(W)$. The hypothesis holds if $\rho^-(\bF)>0$ or if $\kappa^+(W)<\alpha$. Consequently, when $\rho^-(\bF)>0$, $\kappa^-(H)=(\alpha-\rho^+(\bF))_+$ and $\kappa^+(H)\le(\alpha-\rho^-(\bF))_+$, with equality when $\rho^+(\bF)<\alpha$.
\end{proposition}
\begin{proof}
	By Lemma~\ref{lem:id}(d), $H(x)\big/W(x)=\alpha(1-1\big/Q(x))\le\alpha$, and $\liminf_x Q(x)>1$ bounds $H(x)/W(x)$ away from $0$. If $\kappa^+(W)<\alpha$, then $U_W(y)<y^\alpha$ for some $y$ and Corollary~\ref{cor:Q}(b) gives $\liminf_x Q(x)>1$. If $\rho^-(\bF)>0$, then $U_{\bF}(y)<1$ for large $y$, so $1\big/U_{\bF}(1/s)>1$ for small $s$ and $\Lambda^->1$ in Theorem~\ref{thm:const}(b).
\end{proof}

\begin{theorem}\label{thm:Wrv}
	Let $0\le\theta\le\alpha$ and $W(x)\in\RV_\theta$. Then
	\[
	\frac{x^{\alpha}\bF(x)}{W(x)}\to\theta,\qquad \frac{H(x)}{W(x)}\to\alpha-\theta .
	\]
\end{theorem}
\begin{proof}
	This corresponds to \cite[Theorem~1.1]{Kev21} under the identification $\beta=\alpha$, $\rho=\theta$, $h_\beta(x)=\alpha W(x)$, and $V_\beta(x)=H(x)$. In our notation, equations~(1.7) and~(1.8) of \cite{Kev21} read $x^\alpha\bF(x)\big/(\alpha W(x))\to\theta\big/\alpha$ and $H(x)\big/(\alpha W(x))\to 1-\theta\big/\alpha$, respectively, where the implication from the regular variation of $h_\beta(x)$ to these limits is established via Lemma~\ref{lem:sandwich}. The boundary cases $\theta=0$ and $\theta=\alpha$ are addressed in \cite[Remark~1.4]{Kev21}.
\end{proof}

\begin{example}\label{ex:strict}~
	Set $x_1 = 2$, $x_{k+1} = x_k^2$, and $f_k = 2^{-k}x_k^{-2\alpha}$ for $k \ge 1$, and define the step function $\bF(t) = 1$ for $t \in [0, x_1)$ and $\bF(t) = f_k$ for $t \in [x_k, x_{k+1})$. Clearly, $\bF(t)$ is a nonincreasing positive tail. On each block $[x_k, x_{k+1})$, we have\[\int_{x_k}^{x_{k+1}} t^{\alpha-1}\bF(t)\,dt \le \frac{f_k x_{k+1}^{\alpha}}{\alpha} = \frac{2^{-k}}{\alpha},\]which implies that $W(t)$ is bounded and hence $\kappa^+(W) = 0$. Moreover, for any fixed $y \ge 1$, $\bF(t)$ is constant on $[x, xy]$ whenever $x_k \le x$ and $xy < x_{k+1}$, an interval of $x$-values spanning a logarithmic length of $\log(x_k/y) \to \infty$ as $k \to \infty$. Consequently, $U_{\bF}(y) = 1$ for all $y \ge 1$, yielding $\rho^-(\bF) = 0$, whereas $\rho^+(\bF) = \infty$. It follows that $\kappa^+(W) = 0 < \alpha = (\alpha - \rho^-(\bF))_+$, so both equality conditions in Theorem~\ref{thm:Windex}(b) fail.
\end{example}

\section{Asymptotics of the Kendall renewal function}\label{sec:renewal}

The representation $R(x)=(1+h(x))\big/\bG(x)$ of Lemma~\ref{lem:Rrep} turns the tools of Sections~\ref{sec:tail} and~\ref{sec:moments} into statements about $R(x)$. We obtain growth, indices, regular variation and rates, before turning to increments in Section~\ref{sec:blackwell}.

\subsection{The elementary renewal theorem without moment conditions}
\begin{theorem}\label{thm:ert}
	For all $F(x)$, $x^\alpha\big/(\alpha W(x))\le R(x)<2x^\alpha\big/(\alpha W(x))$. Consequently:
	\begin{enumerate}[label=(\alph*)]
		\item if $m(\alpha)<\infty$, then $R(x)\big/x^\alpha\to2\big/m(\alpha)$;
		\item if $m(\alpha)=\infty$, then $R(x)=o(x^\alpha)$ and $R(x)\asymp x^\alpha\big/W(x)$.
	\end{enumerate}
\end{theorem}
\begin{proof}
	The bounds are Lemma~\ref{lem:Rrep} with $0\le h(x)<1$. (a) is proved in \cite[Corollary 2]{JMNO20} and \cite[Proposition 5]{CJO22}. For (b), the two-sided bound already says $R(x)\asymp x^\alpha\big/W(x)$. It remains to show $W(x)\to\infty$. By Lemma~\ref{lem:id}(a), $H(x)=\alpha W(x)-x^\alpha\bF(x)\le\alpha W(x)$, so $W(x)\ge H(x)\big/\alpha$. Now $H(x)=\int_{[0,x]}t^\alpha\,dF(t)$ is nondecreasing with limit $m(\alpha)=\infty$, hence $W(x)\to\infty$ and $R(x)<2x^\alpha\big/(\alpha W(x))=o(x^\alpha)$.
\end{proof}

\subsection{Indices of $R$}
\begin{theorem}\label{thm:Rindex}
	For all $F(x)$, $R(x)$ is O-regularly varying, with $U_R(y)\le2y^\alpha$, and
	\[
	\kappa^{-}(R)=\rho^{-}(\bG),\qquad \kappa^{+}(R)=\rho^{+}(\bG).
	\]
	Also, we have:
	\begin{enumerate}[label=(\alph*)]
		\item If $\rho^+(\bF)<\alpha$, then $\kappa^-(R)=\rho^-(\bF)$, $\kappa^+(R)=\rho^+(\bF)$ and $R(x)\asymp1\big/\bF(x)$.
		\item If $\rho^+(\bF)\ge\alpha$, then $\kappa^+(R)=\alpha$ and $\kappa^-(R)\ge\min(\alpha,\rho^-(\bF))$.
	\end{enumerate}
\end{theorem}
\begin{proof}
	By Lemma~\ref{lem:Rrep}, $R(xy)\big/R(x)=[\bG(x)\big/\bG(xy)]\cdot\varepsilon$ with $\varepsilon\in(1/2,2)$, and Proposition~\ref{prop:reg} gives $\bG(x)\big/\bG(xy)\le y^\alpha$, so $U_R(y)\le2y^\alpha$. Bounded factors disappear after division by $\log y$ and taking $y\to\infty$, so $\log L_R(y)=-\log U_{\bG}(y)+O(1)$ and $\log U_R(y)=-\log L_{\bG}(y)+O(1)$ give the two index identities. 
	
	(a). Theorem~\ref{thm:heavy} gives $\rho^\pm(\bG)=\rho^\pm(\bF)$ and $Q(x)\le K$ for a constant $K$, so $\bF(x) R(x)=1-h^2(x)\ge1-(1-1/K)^2>0$, and $\bF(x) R(x)\le1$. 
	
	(b). Theorem~\ref{thm:heavy} gives $\rho^+(\bG)=\alpha$, and Theorem~\ref{thm:Windex}(b) with Proposition~\ref{prop:Wgrowth}(b) gives $\rho^-(\bG)\ge\alpha-(\alpha-\rho^-(\bF))_+=\min(\alpha,\rho^-(\bF))$.
\end{proof}
When $\bF(x)$ decays more slowly than $x^{-\alpha}$ in the index sense, its decay indices translate directly into the growth indices of $R(x)$. Once $\bF(x)$ decays faster than $x^{-\alpha}$, however, the transform caps the growth of $R(x)$ at $x^{\alpha}$, preventing the recovery of $\bF(x)$ from $R(x)$.

\subsection{Regular variation of $R$}
\begin{theorem}\label{thm:Rrv}
	Let $0\le\lambda\le\alpha$. The following are equivalent:
	\begin{enumerate}[label=(\alph*)]
		\item $R(x)\in\RV_\lambda$;
		\item $\bG(x)\in\RV_{-\lambda}$;
		\item $W(x)\in\RV_{\alpha-\lambda}$. In that case $R(x)\sim(1+\lambda/\alpha)\big/\bG(x)$.
	\end{enumerate}
\end{theorem}
\begin{proof}
	{(b)$\Leftrightarrow$(c).} By Lemma~\ref{lem:id}(a), $W(x)=x^{\alpha}\bG(x)\big/\alpha$ and $\bG(x)=\alpha x^{-\alpha}W(x)$. If $\bG(x)\in\RV_{-\lambda}$, then $W(x)$ is the product of $\bG(x)$ and $x^\alpha\in\RV_\alpha$, yielding $W(x)\in\RV_{\alpha-\lambda}$, which is~(c). Conversely, if $W(x)\in\RV_{\alpha-\lambda}$, then $\bG(x)$ is the product of $W(x)$ and $\alpha x^{-\alpha}\in\RV_{-\alpha}$, giving $\bG(x)\in\RV_{-\lambda}$, which is~(b). Thus (b) and~(c) are equivalent.
	
	{(a)$\Rightarrow$(b).} Karamata's theorem yields $\int_0^x t^{\alpha-1}R(t)\,dt \sim x^\alpha R(x)\big/(\alpha+\lambda)$ as $x\to\infty$. Applying the representation of $G_B(x)$ from the Subsection~\ref{TheKendallrenewalfunctionanditsexactrepresentation}, we obtain\[ \frac{1}{\bG(x)} = G_R(x) = \alpha x^{-\alpha}\int_0^x t^{\alpha-1}R(t)\,dt \sim \frac{\alpha}{\alpha+\lambda}R(x),\]and hence $\bG(x)\sim (\alpha+\lambda)\big/(\alpha R(x))\in\RV_{-\lambda}$.
	
	{(b)$\Rightarrow$(a).} Define $V(x)=\int_0^x t^{\alpha-1}R(t)\,dt = x^\alpha\big/(\alpha\bG(x))\in\RV_{\alpha+\lambda}$. Since $R$ is nondecreasing, for any $y>1$ we have\[\frac{\alpha\bigl(V(x)-V(x/y)\bigr)}{x^{\alpha}(1-y^{-\alpha})} \le R(x) \le \frac{\alpha\bigl(V(xy)-V(x)\bigr)}{x^{\alpha}(y^{\alpha}-1)}.\]Multiplying through by $\bG(x)$ and substituting $\alpha\bG(x)V(x)\big/x^\alpha=1$, the regular variation of $V(x)$ gives\[\frac{1-y^{-(\alpha+\lambda)}}{1-y^{-\alpha}} \le \liminf_x R(x)\bG(x) \le \limsup_x R(x)\bG(x) \le \frac{y^{\alpha+\lambda}-1}{y^{\alpha}-1}.\]Letting $y\downarrow 1$, both outer bounds converge to $(\alpha+\lambda)\big/\alpha$, which completes the proof.
\end{proof}
Theorem~\ref{thm:Rrv} requires no regularity assumptions on $\bF(x)$. One direction of this result is already known in the literature: if $H(x)\in\RV_\theta$ for $0\le\theta<\alpha$, Lemma~5(ii) of \cite{JMNO20} yields $W(x)\sim\alpha H(x)\big/(\alpha-\theta)\in\RV_\theta$, and \cite[Corollary~1]{JMNO20} gives $R(x)\sim(\alpha-\theta)(2\alpha-\theta)x^\alpha\big/(\alpha^2 H(x))$. This corresponds to the implication (c)$\Rightarrow$(a) with $\lambda=\alpha-\theta\in(0,\alpha]$, together with the stated asymptotic relations. However, the full equivalence among (a), (b), and (c) across the entire parameter range $0\le\lambda\le\alpha$, and, in particular, the converse deduction from $R(x)$ back to $\bG(x)$, is not established there. Recovering the corresponding statements for $\bF(x)$ and $H(x)$ then follows via Theorem~\ref{thm:Wrv}.

\begin{corollary}\label{cor:Rrv}~
	\begin{enumerate}[label=(\alph*)]
		\item For $0<\lambda<\alpha$: $R(x)\in\RV_\lambda\Leftrightarrow\bF(x)\in\RV_{-\lambda}\Leftrightarrow H(x)\in\RV_{\alpha-\lambda}$, and then $R(x)\bF(x)\to1-\lambda^2\big/\alpha^2$.
		\item For $\lambda=0$: $R(x)\in\RV_0\Leftrightarrow\bF(x)\in\RV_0$, and then $R(x)\bF(x)\to1$.
		\item For $\lambda=\alpha$: $R(x)\in\RV_\alpha\Leftrightarrow W(x)$ is slowly varying, and then $R(x)\sim2x^\alpha\big/(\alpha W(x))$.
	\end{enumerate}
\end{corollary}
\begin{proof}
	For $0<\lambda<\alpha$, the implications starting from $H(x)$ are established in \cite{JMNO20}: if $H(x)\in\RV_{\alpha-\lambda}$, then $R(x)\in\RV_\lambda$ by \cite[Corollary~1]{JMNO20}, $\bF(x)\in\RV_{-\lambda}$ by \cite[Remark~(2) after Corollary~2]{JMNO20}, and combining $x^\alpha\bF(x)\big/H(x)\to(\alpha-\lambda)\big/\lambda$ with \cite[Corollary~1]{JMNO20} yields $R(x)\bF(x)\to 1-\lambda^2\big/\alpha^2$.
	
	Because the converses, the boundary cases $\lambda=0$ and $\lambda=\alpha$, and the role of $W(x)$ are not addressed there, their complete proof follows. Suppose first that $R(x)\in\RV_\lambda$. Then $W(x)\in\RV_{\alpha-\lambda}$, and applying Theorem~\ref{thm:Wrv} with $\theta=\alpha-\lambda$ yields $\bF(x)\in\RV_{-\lambda}$ for $\lambda<\alpha$, together with $h(x)\to\lambda\big/\alpha$. Conversely, if $\bF(x)\in\RV_{-\lambda}$ with $\lambda<\alpha$, then Theorem~\ref{thm:const}(c) gives $\bG(x)\sim\alpha\bF(x)\big/(\alpha-\lambda)$, whence $\bG(x)\in\RV_{-\lambda}$ and therefore $R(x)\in\RV_\lambda$. The equivalence with the regular variation of $H(x)$ follows from Kevei's converse implication ($H(x)\Rightarrow W(x)$) in \cite{Kev21}. Finally, the identity $R(x)\bF(x)=1-h^2(x)$ yields $R(x)\bF(x)\to 1-\lambda^2\big/\alpha^2$. (c) follows directly from Theorem~\ref{thm:Rrv} upon noting that $(\alpha+\lambda)\big/\alpha=2$.
\end{proof}

\subsection{Rates}

\begin{theorem}\label{thm:rates}
	Let $m(\alpha)<\infty$ and define $\varphi(x)=x^\alpha\bF(x)$ and $\bar W(x)=\int_x^\infty t^{\alpha-1}\bF(t)\,dt$. We have:
	\begin{enumerate}[label=(\alph*)]
		\item If $\bar W\big/\varphi(x)\to\tau\in[0,\infty)$, then \[\frac{2/m(\alpha)-R(x)/x^\alpha}{\varphi(x)}\to\frac{1-2\alpha\tau}{m^2(\alpha)}.\]
		\item If $\bar W(x)\big/\varphi(x)\to\infty$, then 
		\[\frac{R(x)/x^\alpha-2/m(\alpha)}{\bar W(x)}\to\frac{2\alpha}{m^2(\alpha)}.\]
	\end{enumerate}
\end{theorem}
\begin{proof}
	Assume $m(\alpha)<\infty$. Writing $D(x)=\alpha W(x)=m(\alpha)-\alpha\bar W(x)$, Lemma~\ref{lem:Rrep} yields $R(x)\big/x^{\alpha}=2\big/D(x)-\varphi(x)\big/D^{2}(x)$, which rearranges into the exact identity
	\[\frac{2}{m(\alpha)}-\frac{R(x)}{x^{\alpha}}=\frac{\varphi(x)}{\alpha^2 W^2(x)}-\frac{2\alpha\bar W(x)}{m(\alpha)\alpha W(x)}. 
	\]
	Dividing both sides by $\varphi(x)$ yields~(a) and dividing by $\bar W(x)$ yields~(b), upon noting that $D(x)\to m(\alpha)$.
\end{proof}
When $\bF(x)\in\RV_{-\beta}$ with $\beta>\alpha$, Karamata's theorem yields $\tau=1\big/(\beta-\alpha)$, and the limit in Theorem~\ref{thm:rates}(a) evaluates to $(\beta-3\alpha)/\bigl((\beta-\alpha)m^2(\alpha)\bigr)$. When $\bF(x)$ belongs to the $\Gamma$-class with auxiliary function $g(x)=o(x)$, we have $\bar W(x)\sim \bigl(g(x)/x\bigr)\varphi(x)$, so $\tau=0$ and the limit equals $1\big/m^2(\alpha)$. Both results agree with \cite[Theorems~6 and~7]{CJO22}, whose proofs establish case~(a) in these two regimes. By contrast, the case Theorem~\ref{thm:rates}(b) covers a genuinely new parameter regime: it applies, for instance, to a suitably normalized tail $\bF(x)\propto x^{-\alpha}(\log x)^{-2}$, for which $\bar W(x)\sim 1/\log x$ and $\varphi(x)\sim (\log x)^{-2}$, yielding $\tau=\infty$.

\section{Blackwell laws}\label{sec:blackwell}

This is the main part of the paper. We characterize the Blackwell relation for $R(x+y)-R(x)$, quantify its error, and describe what survives when $\bG(x)$ is not regularly varying.

\subsection{The Blackwell law and its failure}
For $x,y>0$ write $\Delta F=F(x+y)-F(x)$, the mass of $F$ in the window $(x,x+y]$.

\begin{lemma}\label{lem:incr}
	For $x,y>0$,
	\[
	R(x+y)-R(x)=2A-\bF(x)\,D+\frac{\Delta F}{\bG(x+y)^{2}},
	\]
	where
	\[
	A=\int_x^{x+y}\frac{\alpha h(t)}{t\,\bG(t)}\,dt,\quad D=\int_x^{x+y}\frac{2\alpha h(t)}{t\,\bG(t)^{2}}\,dt .
	\]
	If $\bF(x)\le\bG(x+y)$, then $R(x+y)-R(x)\ge\Delta F\big/\bG(x+y)^2$.
\end{lemma}
\begin{proof}
	By Lemma~\ref{lem:Rrep} and the identity $1+h(x)=2-\bF(x)\big/\bG(x)$, we obtain $R(x)=2\big/\bG(x)-\bF\big/\bG^2(x)$. Furthermore, Lemma~\ref{lem:id}(c) yields $d(1/\bG(t))=\alpha h(t)\big/(t\bG(t))\,dt$ and $d(\bG^{-2}(t))=2\alpha h(t)\big/(t\bG^2(t))\,dt$. Decomposing$$ \frac{\bF(x+y)}{\bG(x+y)^2}-\frac{\bF(x)}{\bG(x)^2} = -\frac{\Delta F}{\bG(x+y)^2}+\bF(x)\bigl(\bG^{-2}(x+y)-\bG^{-2}(x)\bigr), $$the claimed identity follows directly upon integrating over $(x,x+y]$. For the inequality, note that$$ 2A-\bF(x)D=\int_x^{x+y}\frac{2\alpha h(t)}{t\bG(t)}\left(1-\frac{\bF(x)}{\bG(t)}\right)dt\ge 0, $$since $\bG(t)\ge\bG(x+y)\ge\bF(x)$ for all $t\in(x,x+y]$.
\end{proof}
In the resulting decomposition of $R(x+y)-R(x)$, the first two terms are smooth integrals against the bounded function $h(x)$, whereas the third isolates all local irregularity of $F(x)$. The decomposition follows the proof in \cite[Section 4]{CJO22}, which applies the mean value theorem to the first term; the resulting exact integral representation in terms of $h(x)$, together with its lower bound, underpins the analysis in the subsequent sections.

The next result serves as a key tool in establishing the main theorems of the paper.

\begin{proposition}\label{prop:index}
	Define $M^+(s)=\limsup_x s^{-1}\int_0^sh(xe^v)\,dv$, $M^-(s)=\liminf_x s^{-1}\int_0^sh(xe^v)\,dv$,  $h^+=\lim_{s\to\infty}M^+(s)$ and $h^-=\lim_{s\to\infty}M^-(s)$. We have:
	\begin{enumerate}[label=(\alph*)]
		\item $\bG(xy)\big/\bG(x)=\exp\bigl(-\alpha\int_{0}^{\log y}h(xe^v)\,dv\bigr)$.
		\item The limits $h^\pm$ exist, $0\le h^-\le h^+\le1$, $\rho^+(\bG)=\alpha h^+$ and $\rho^-(\bG)=\alpha h^-$; $\kappa^-(R)=\alpha h^-$ and $\kappa^+(R)=\alpha h^+$.
		\item $\bG(x)\in\RV_{-\lambda}$ if and only if $h(x)\to\lambda/\alpha$. Otherwise $h(x)$ has at least two limit points and $\bG(x)$ is still O-regularly varying.
	\end{enumerate}
\end{proposition}
\begin{proof}
	{(a).} This follows directly from Lemma~\ref{lem:id}(c).

	{(b).} Setting $s=\log y$, (a) yields $L_{\bG}(y)=\exp\bigl(-\alpha sM^+(s)\bigr)$ and $U_{\bG}(y)=\exp\bigl(-\alpha sM^-(s)\bigr)$ for $y\ge1$. Define $A^\pm(s)=sM^\pm(s)$, that is, $A^+(s)=\limsup_x\int_0^sh(xe^v)\,dv$ and $A^-(s)=\liminf_x\int_0^sh(xe^v)\,dv$. Since $h(x)\ge0$, both functions are nondecreasing in $s$. For $s_1,s_2>0$,
	\[
	\int_0^{s_1+s_2}h(xe^v)\,dv=\int_0^{s_1}h(xe^v)\,dv+\int_0^{s_2}h(x'e^u)\,du,\qquad x'=xe^{s_1}.
	\]
	Taking $\limsup_x$ of both sides, and using that the $\limsup$ of a sum is at most the sum of the $\limsup$'s, gives $A^+(s_1+s_2)\le A^+(s_1)+A^+(s_2)$, so $A^+$ is monotone and subadditive. The same decomposition with $\liminf_x$ gives $A^-(s_1+s_2)\ge A^-(s_1)+A^-(s_2)$, so $A^-$ is monotone and superadditive. By Lemma~\ref{lem:fekete}(b), $M^+(s)=A^+(s)\big/s\to\inf_{s>0}A^+(s)\big/s=h^+$, and by Lemma~\ref{lem:fekete}(a), $M^-(s)=A^-(s)\big/s\to\sup_{s>0}A^-(s)\big/s=h^-$ as $s\to\infty$. Finally $M^-(s)\le M^+(s)$, because a $\liminf$ is at most the $\limsup$, and $0\le M^\pm(s)\le1$, because $0\le h(x)<1$. Letting $s\to\infty$ gives $0\le h^-\le h^+\le1$.
	
	Since $\bG(x)$ is positive and nonincreasing, Lemma~\ref{lem:potter}(a) gives
	\[
	\rho^+(\bG)=\lim_{y\to\infty}\frac{-\log L_{\bG}(y)}{\log y}=\alpha\lim_{s\to\infty}M^+(s)=\alpha h^+,\qquad \rho^-(\bG)=\lim_{y\to\infty}\frac{-\log U_{\bG}(y)}{\log y}=\alpha h^- .
	\]
	Furthermore, by Theorem~\ref{thm:Rindex}, we have $\kappa^-(R)=\alpha h^-$ and $\kappa^+(R)=\alpha h^+$.
	
	{(c).} If $h(x)\to\lambda\big/\alpha$, the exponent in part~(a) converges to $-\lambda\log y$, whence $\bG(x)\in\RV_{-\lambda}$. Conversely, if $\bG(x)\in\RV_{-\lambda}$, then $W(x)=x^\alpha\bG(x)\big/\alpha\in\RV_{\alpha-\lambda}$; applying Theorem~\ref{thm:Wrv} with $\theta=\alpha-\lambda$ yields $H(x)\big/W(x)\to\lambda$, or equivalently $h(x)=H(x)\big/\bigl(\alpha W(x)\bigr)\to\lambda\big/\alpha$.
\end{proof}

\begin{proposition}\label{prop:one}
	Let $\lambda\in\mathbb R$. If $x(R(x+y)-R(x))\big/R(x)\to\lambda y$ for a single $y>0$, then $0\le\lambda\le\alpha$, $\bG(x)\in\RV_{-\lambda}$ and $h(x)\to\lambda\big/\alpha$.
\end{proposition}
\begin{proof}
	Write $R(x+y)\big/R(x) = 1 + (\lambda y + r(x))\big/x$ with $r(x)\to 0$. Fix $z>1$, define $N = \lfloor (z-1)x/y \rfloor$, and set $x_k = x + ky$ for $0\le k < N$. Taking logarithms and summing over $k=0,\dots,N-1$, we observe that as $x\to\infty$, the remainder terms $r(x_k)/x_k$ sum to $o(1)$ uniformly, the quadratic Taylor error terms sum to $O(1/x)$, and $\sum_{k=0}^{N-1} y\big/x_k \to \log z$. Consequently, $R(x+Ny)\big/R(x)\to z^{\lambda}$. By the monotonicity of $R(x)$, interpolating between the grid points $x_k$ yields $R(zx)/R(x)\to z^{\lambda}$ for all $z>1$, so $R(x)\in\RV_{\lambda}$. Finally, $\lambda\ge 0$ because $R(x)$ is nondecreasing, $\lambda\le\alpha$ because $R(x)=O(x^\alpha)$ by Theorem~\ref{thm:ert}, and combining Theorem~\ref{thm:Rrv} with Proposition~\ref{prop:index}(c) yields $\bG(x)\in\RV_{-\lambda}$ and $h(x)\to\lambda\big/\alpha$.
\end{proof}
Note that if $\bG(x)$ is not regularly varying, the relation $x(R(x+y)-R(x))\big/R(x)\to\lambda y$ for a constant $\lambda$ fails.

\begin{theorem}\label{thm:blackwell}
	Let $0\le\lambda\le\alpha$ and $y>0$. The following are equivalent:
	\begin{enumerate}[label=(\alph*)]
		\item $x(R(x+y)-R(x))\big/R(x)\to\lambda y$.
		\item $\bG(x)\in\RV_{-\lambda}$ and $x\,\Delta F\big/\bG(x)\to\lambda y(1-\lambda/\alpha)$.
	\end{enumerate}
\end{theorem}
\begin{proof}
	{(a)$\Rightarrow$(b).} Proposition~\ref{prop:one} gives $\bG(x)\in\RV_{-\lambda}$ and $h(x)\to\lambda\big/\alpha$. The computation below then converts~(a) into the corresponding limit for $x\Delta F\big/\bG(x)$.
	
	{(b)$\Rightarrow$(a).} Apply Lemma~\ref{lem:incr}. Uniformly for $t\in[x,x+y]$, we have $h(t)\to\lambda\big/\alpha$ and $\bG(t)\big/\bG(x)\to 1$, the latter by Proposition~\ref{prop:reg}. Consequently, $x\bG(x)A\to\lambda y$ and $x\bG(x)^2D\to 2\lambda y$, where $D$ is defined in that lemma. Since $\bF(x)\big/\bG(x)=1-h(x)\to 1-\lambda\big/\alpha$, it follows that $x\bG(x)\bF(x)D\to 2\lambda y(1-\lambda/\alpha)$. For the third term, setting $\tau_y(x)=x\Delta F\big/\bG(x)$ yields $x\bG(x)\Delta F\big/\bG(x+y)^2=\bigl(1+o(1)\bigr)\tau_y(x)$. Combining these estimates gives
	\[x\bG(x)\bigl(R(x+y)-R(x)\bigr)\ \to\ 2\lambda y-2\lambda y\Bigl(1-\frac{\lambda}{\alpha}\Bigr)+\tau_y=\frac{2\lambda^{2}y}{\alpha}+\tau_y,
	\]
	where $\tau_y=\lim\tau_y(x)$. Because $R(x)\bG(x)=1+h(x)\to 1+\lambda\big/\alpha$, dividing through by $R(x)\bG(x)$ yields
	\[\frac{x\bigl(R(x+y)-R(x)\bigr)}{R(x)}\ \to\ \frac{2\lambda^2 y/\alpha+\tau_y}{1+\lambda/\alpha},
	\]
	which equals $\lambda y$ if and only if $\tau_y=\lambda y(1-\lambda/\alpha)$. Reversing the same chain of identities establishes~(a)$\Rightarrow$(b).
\end{proof}
When $\lambda=\alpha$, Theorem~\ref{thm:blackwell}(b) states that $\bG(x)\in\RV_{-\alpha}$ and $x\Delta F/\bG(x)\to 0$. Under $m(\alpha)<\infty$, this reduces to $x^{\alpha+1}\Delta F\to 0$, which recovers the sufficient condition of \cite[Theorem~4.1]{CJO22} and holds automatically whenever $m(\alpha+1)<\infty$. For $0\le\lambda<\alpha$, earlier results are established in \cite[Theorem~4 and Corollary~3]{JMNO20} for densities satisfying $tH'(t)\big/H(t)\to\theta=\alpha-\lambda$. Their limiting constant agrees with ours. Combining $R(x)\sim(\alpha-\theta)(2\alpha-\theta)x^\alpha\big/(\alpha^2 H(x))$ with $R'(x)\sim c\,x^{\alpha-1}\big/H(x)$, where $c=(\alpha-\theta)^2(2\alpha-\theta)\big/\alpha^2$, yields $xR'(x)\big/R(x)\to\alpha-\theta=\lambda$. Note that this derivative condition already forces $H(x)\in\RV_\theta$ and hence $\bG(x)\in\RV_{-\lambda}$. By contrast, Theorem~\ref{thm:blackwell} requires neither the existence of a density nor regular variation of a derivative. Moreover, because it provides a complete characterization, it also identifies precisely when the Blackwell-type relation fails. Finally, Theorem~\ref{thm:blackwell}(b) is independent of $y>0$. Any interval of length $ky_0$ ($k\in\mathbb{N}$) decomposes into $k$ adjacent translates of an interval of length $y_0$, and the monotonicity of $F(x)$ covers intermediate lengths.

\begin{corollary}\label{cor:dens}
	If $F(x)$ has a density $f(x)$ with $xf(x)\big/\bF(x)\to\lambda\in[0,\alpha]$, then for all $y>0$, $x(R(x+y)-R(x))\big/R(x)\to\lambda y$.
\end{corollary}
\begin{proof}
	Integrating the logarithmic derivative yields $\bF(x)\in\RV_{-\lambda}$. When $\lambda<\alpha$, Theorem~\ref{thm:const}(c) implies $\bG(x)\in\RV_{-\lambda}$. When $\lambda=\alpha$, we can write $t^{\alpha-1}\bF(t)=\ell(t)/t$ for a slowly varying function $\ell(t)$, so $W(x)$ is slowly varying by Karamata's theorem and hence $\bG(x)\in\RV_{-\alpha}$. Over the interval $(x,x+y]$, we have $\Delta F = (\lambda+o(1))y\bF(x)\big/x$ and $\bF(x)\big/\bG(x)\to 1-\lambda\big/\alpha$, which gives $\tau_y(x) = x\Delta F\big/\bG(x)\to\lambda y(1-\lambda/\alpha)$ for $\lambda<\alpha$. For $\lambda=\alpha$, we obtain $\bF(x)\big/\bG(x) = x^\alpha\bF(x)\big/\bigl(\alpha W(x)\bigr)\to 0$ because $\ell(x)\big/W(x)\to 0$, and therefore $\tau_y(x)\to 0$. The conclusion then follows immediately from Theorem~\ref{thm:blackwell}.
\end{proof}
For $0<\lambda<\alpha$, the hypothesis $xf(x)\big/\bF(x)\to\lambda$ implies $tH'(t)\big/H(t)\to\alpha-\lambda$ via \cite[Lemma~5(i)]{JMNO20}, since $xH'(x)\big/H(x) = \bigl(xf(x)\big/\bF(x)\bigr)\bigl(x^\alpha\bF(x)\big/H(x)\bigr)$. In this parameter range, Corollary~\ref{cor:dens} reduces to a special case of \cite[Theorem~4(ii)]{JMNO20}. However, the boundary cases $\lambda=0$ and $\lambda=\alpha$ are not covered by that result, whereas our formulation accommodates both and allows $m(\alpha)=\infty$ throughout $0\le\lambda<\alpha$.

\begin{examples}\label{ex:notenough}~
	\begin{enumerate}
		\item 
		Let $\alpha=1$ and $1<\beta<2$. Let $N$ be the continuous piecewise linear function satisfying $N(x)=n$ on $[2^n,2^{n+1}-1]$ and increasing linearly from $n$ to $n+1$ on $[2^{n+1}-1,2^{n+1}]$ for each $n\ge 2$. Define $\bF(x)=c\,x^{-\beta}\big/N(x)$ for $x\ge 4$, where $c=2\cdot 4^\beta$, and set $\bF(x)=1$ on $[0,4]$. Then $\bF(x)$ is a continuous, nonincreasing tail function; moreover, $N(x)\sim\log_2 x$ as $x\to\infty$, so $\bF(x)\in\RV_{-\beta}$. Since $\beta>\alpha=1$, we have $m(1)<\infty$, $\bG(x)\sim m(1)x^{-1}$, and $R(x)\in\RV_1$ by Theorem~\ref{thm:Rrv}. Now consider the interval $[x_n,x_n+1]$ with $x_n=2^{n+1}-1$. Over this interval, $\Delta F = \bF(x_n)-\bF(x_n+1)$ is at least $c\,2^{-(n+1)\beta}\bigl(1/n-1/(n+1)\bigr)$, whence
		\[x_n^2\Delta F \ge c'\frac{2^{(n+1)(2-\beta)}}{n^2} \to \infty \quad \text{as } n\to\infty, 
		\]
		for a suitable constant $c'>0$. Because $Q(x)\to\infty$, the condition $\bF(x_n)\le\bG(x_n+1)$ holds for all sufficiently large $n$. Applying Lemma~\ref{lem:incr} then yields
		\[R(x_n+1)-R(x_n) \ge \bigl(1+o(1)\bigr)\frac{x_n^2\Delta F}{m(1)^2} \to \infty \quad \text{as } n\to\infty. 
		\]
		By contrast, the Blackwell-type relation would predict a bounded increment converging to $2\big/m(1)$. Thus $R(x)\in\RV_1$ alone does not imply the Blackwell law, and Theorem~\ref{thm:blackwell} isolates the exact missing local condition, namely $\tau_1(x_n)\to\infty$ $\text{as } n\to\infty$.
		\item 
		Let $\alpha=2$ and $\lambda=1$. For $k\ge2$ put $x_k=2^{2^k}$, $w_k=1\big/k$ and $M_k=x_k^{-2}$, and let $s_k$ be the tent on $[x_k,x_k+w_k]$ with peak $M_k$ and mass $m_k=M_kw_k\big/2=w_k\big/(2x_k^2)$. With $\varepsilon(x)=\sum_k\int_x^\infty s_k$, define
		\[
		\bF(x)=c\Bigl(\frac1x+\varepsilon(x)\Bigr)\ \text{on }[1,\infty),\qquad \bF(x)=1\ \text{on }[0,1),\qquad c=\frac1{1+\varepsilon(1)} .
		\]
		This is a continuous nonincreasing tail with density $f(x)=c\,(x^{-2}+\sum_ks_k)$. For $x\le x_k$, $\varepsilon(x)\le2m_k$ gives $x\varepsilon(x)\le w_k\big/x_k\to0$, so $\bF(x)\sim c\big/x\in\RV_{-1}$.
		
		The spikes add at most $(x_j+1)^2m_j\le1$ each to $\int_1^x t^2f(t)\,dt$, and there are $O(\log\log x)$ of them below $x$, so $H(x)=\int_1^xt^2f(t)\,dt=c\,x\,(1+o(1))$. Hence $\bG(x)=\bF(x)+x^{-2}H(x)\sim2c\big/x\in\RV_{-1}$ and $h(x)\to1\big/2=\lambda\big/\alpha$. For fixed $y>0$ and a window $[x,x+y]$, the smooth part has mass $c\,y\,x^{-2}(1+o(1))$ and gives $x\Delta F\big/\bG(x)\to y\big/2=\lambda y(1-\lambda/\alpha)$. A spike inside the window adds $x\,c\,m_k\big/\bG(x)\sim x^2m_k\big/2\sim w_k\big/4\to0$. Therefore Theorem~\ref{thm:blackwell}(b) holds, so $x(R(x+y)-R(x))\big/R(x)\to y$ for every $y>0$. Since $R(x)\sim3\big/(2\bG(x))\sim3x\big/(4c)$. This is the classical form $R(x+y)-R(x)\to3y\big/(4c)$. However, the assumptions of \cite[Theorem~4 and Corollary~3]{JMNO20} do not hold because the key ratios $tH'(x)\big/H(x)$ and $xf(x)\big/\bar{F}(x)$ equal $1$ away from the peaks but jump to $2$ at the peaks, preventing convergence and making Corollary~\ref{cor:dens} inapplicable. Even so, the Blackwell law still holds because the spikes only disrupt pointwise values of $f(x)$, while the window masses tested by Theorem~\ref{thm:blackwell} stay small.
		
		\item For the log-periodic tail $\bF(x) = x^{-1}(2 + \sin v)\big/2$ with $v = \log x$ and $\alpha = 2$), the ratio $xf(x)\big/\bF(x)$ oscillates continuously in $[0.423, 1.577]$, meaning $\bF(x) \notin \RV$. Similarly, the transform's index function, that satisfies $h(x)=h_{\infty}(v)+O(1/x)$ with $h_{\infty}(v)=(2-\cos v)\big/(5+\sin v-\cos v)$, converges to the $2\pi$-periodic function $h_\infty(v)$, which has mean $1\big/2$ and takes values in $[0.311, 0.689]$. While long-term logarithmic averages stabilize, giving matching growth indices $\rho^\pm(\bG) = \rho^\pm(R) = 1$, the persistent oscillations ensure $\bG(x) \notin \RV$ and $R(x) \notin \RV$. Hence Proposition~\ref{prop:one} immediately confirms that ${x(R(x+y)-R(x))}\big/{R(x)} \to \lambda y$ fails for every $y > 0$ and $\lambda \in [0,2]$. This breaks Theorem~\ref{thm:blackwell}(a)$\Rightarrow$(b) at its very first condition regardless of window mass behavior. Instead of converging to a single slope $\lambda y$, the normalized increment satisfies
		\[\frac{x\bigl(R(x+y)-R(x)\bigr)}{R(x)} = y\,\ell(v) + o(1),
		\]
		where $\ell(v)=2h_{\infty}(v)+h'_{\infty}(v)\big/(1+h_{\infty}(v))$ is $2\pi$-periodic with mean $1$ and range $[0.583, 1.393]$. Neither a constant slope nor the local slope $\alpha h(x)$ applies, because $x(h(x+y)-h(x)) \to y\,h_\infty'(v) \not\to 0$. This example shows that even when a density exists, average regularity holds, and upper/lower growth indices match, the Blackwell relation can still fail universally. Nothing in \cite{JMNO20,CJO22} detects this, whereas the necessity conditions of Proposition~\ref{prop:one} and Theorem~\ref{thm:blackwell} catch it.
		
	\end{enumerate}
	
\end{examples}

\subsection{Second-order rates}
Throughout this section, fix $y > 0$, and define $\Delta h = h(x+y) - h(x)$, $w_y(x) = x\Delta h$, $\theta = \bG(x)\big/\bG(x+y)$, $\tau_y(x) = x\Delta F\big/\bG(x)$, $u(t) = 1\big/(t\bG(t))$, and $\Delta(1/\bG) = 1\big/\bG(x+y) - 1\big/\bG(x)$.

\begin{lemma}\label{lem:second}
	Let $x>0$ so that $y\big/x\leq\zeta$ for a constant $\zeta$.
	\begin{enumerate}[label=(\alph*)]
		\item $R(x+y)-R(x) = \dfrac{\Delta h}{\bG(x+y)} + (1+h(x))\Delta(1/\bG)$.
		\item $\Delta h = \dfrac{\Delta F}{\bG(x+y)} - \bF(x)\Delta(1/\bG)$.
		\item For $x\big/y\leq\zeta$, $\displaystyle \Delta(1/\bG) = u(x)\left(\alpha\int_x^{x+y} h(t)\,dt + r\right)$, where $\displaystyle r=\alpha\int_x^{x+y} h(t)\left(\frac{u(t)}{u(x)}-1\right)\,dt$ satisfies $|r| \le C y^2\big/x$ for a constant $C > 0$ depending only on $\alpha$ and $\zeta$.
	\end{enumerate}
\end{lemma}

\begin{proof}
	{(a).} Substituting $R(x) = (1+h(x))\big/\bG(x)$ and decomposing the increment yields
	\[
	R(x+y) - R(x) = \frac{1+h(x+y)}{\bG(x+y)} - \frac{1+h(x)}{\bG(x)} = \frac{\Delta h}{\bG(x+y)} + (1+h(x))\Delta(1/\bG).
	\]
	
	{(b).} Using $h(x) = 1 - \bF(x)\big/\bG(x)$ together with $\bF(x+y) - \bF(x) = -\Delta F$, we obtain
	\[
	\Delta h = \frac{\bF(x)}{\bG(x)} - \frac{\bF(x+y)}{\bG(x+y)} = \frac{\Delta F}{\bG(x+y)} - \bF(x)\Delta(1/\bG).
	\]
	
	{(c).} By Lemma~\ref{lem:id}(c), $d(1/\bG(t))=\alpha h(t)u(t)\,dt$. So $\Delta(1/\bG) = \alpha\int_x^{x+y} h(t)u(t)\,dt$. Then, we have
	\[\Delta(1/\bG) = u(x)\left(\alpha\int_x^{x+y} h(t)\,dt+r\right).
	\]
	Applying Proposition~\ref{prop:reg} with $s=1+y\big/x$ yields $(1+y/x)^{-\alpha}\bG(x)\leq\bG(x+y)\leq\bG(x)$. Dividing the first inequality by $\bG(x+y)$ and the second by $\bG(x)$ gives $1 \le \theta \le (1+y/x)^\alpha$.
	Hence, for every $t \in [x, x+y]$,
	\[
	\Bigl(1+\frac{y}{x}\Bigr)^{-1} \le \frac{x}{t} \le \frac{u(t)}{u(x)} = \frac{x}{t}\frac{\bG(x)}{\bG(t)} \le \Bigl(\frac{t}{x}\Bigr)^{\alpha-1} \le \Bigl(1+\frac{y}{x}\Bigr)^{\max(\alpha-1,0)},
	\]
	so $|u(t)/u(x) - 1| \le C y\big/x$ where $C = \max\left(\alpha-1,(1+\zeta)^{\max(\alpha-1,0)}/\zeta\right)$. Factoring out $u(x)$ and noting that $0 \le h(t) \le 1$ gives
	\[
	|r| = \alpha \biggl|\int_x^{x+y} h(t)\Bigl(\frac{u(t)}{u(x)} - 1\Bigr)\,dt\biggr| \le \frac{\alpha C y^2}{x},
	\]
	which establishes the desired bound.
\end{proof}

\begin{theorem}\label{thm:second}
	For any $F(x)$, $\lambda \in \mathbb{R}$, and $y > 0$, define
	\[
	E = R(x+y) - R(x) - \frac{\lambda y}{x} R(x).
	\]
	Then
	\[
	\frac{x E}{R(x)} = \frac{\theta w_y(x)}{1+h(x)} + \int_x^{x+y} \bigl(\alpha h(t) - \lambda\bigr)\,dt + r,
	\]
	where $r$ is defined in Lemma~\ref{lem:second}(c).
\end{theorem}

\begin{proof}
	By Lemma~\ref{lem:Rrep}, $R(x)=(1+h(x))\big/\bG(x)$, hence $x\big/R(x)=x\bG(x)\big/(1+h(x))$. Lemma~\ref{lem:second}(a) gives
	\[
	E=\frac{\Delta h}{\bG(x+y)}+(1+h(x))\Delta(1/\bG)-\frac{\lambda y}{x}R(x),
	\]
	and we multiply this identity by $x\big/R(x)$, getting
	\[
	\begin{aligned}
		\frac{xE}{R(x)} &= \frac{\bG(x)}{\bG(x+y)}\cdot\frac{x\,\Delta h}{1+h(x)}+\frac{\Delta(1/\bG)}{u(x)}-\lambda y \\
		&= \frac{\theta\,w_y(x)}{1+h(x)}+\alpha\int_x^{x+y}h(t)\,dt+r-\lambda y \\
		&= \frac{\theta\,w_y(x)}{1+h(x)}+\int_x^{x+y}(\alpha h(t)-\lambda)\,dt+r.
	\end{aligned}
	\]
\end{proof}

Notably, Theorem~\ref{thm:second} requires no regular variation assumptions, leaving $\lambda \in \mathbb{R}$ as a free parameter. Structurally, the first term on the right-hand side captures the local drift of $h(t)$ on the $x$-scale, while the integral quantifies the cumulative deviation of the index function $\alpha h(t)$ from the trial slope $\lambda$.

\begin{theorem}
	\label{thm:rateform}
	Assume $\bG(x)\in\RV_{-\lambda}$ with $0\le\lambda\le\alpha$, and $x \ge 1$ such that $y\big/x\le\zeta$. Let $s=\lambda\big/\alpha$, $\varepsilon(x)=h(x)-s$, and $\nu(x)=\sup_{t\ge x}|\varepsilon(t)|$. Define the average error $\bar{e}_y(x) = \int_x^{x+y}\varepsilon(t)dt\big/y$ and $D_y(x) = \tau_y(x)-\lambda y(1-s)$. Then $\nu(x)\to 0$ and
	\[ \frac{xE}{R(x)} = M(x) + Res(x), \]
	where $M(x) = \left(D_y(x) + \lambda y(\varepsilon(x)+2\bar{e}_y(x)) + 2\alpha y\varepsilon(x)\bar{e}_y(x)\right)\big/(1+h(x))$.
	There exists a constant $C$ (depending on $\alpha, \zeta, y$) such that:
	\begin{enumerate}[label=(\alph*)]
		
		\item $M(x) = {D_y(x)}\big/({1+s}) + o(1+|D_y(x)|)$, with $|M(x)| \le C(|D_y(x)|+\nu(x))$. Also, $M(x)\to 0 \iff D_y(x)\to 0$.
		\item Let $K=\lambda(2\lambda s-\lambda-s)$. Then ${Res}(x) = ({2\lambda y \tau_y(x)+Ky^2})\big/({(1+s)x}) + O\left(({1+\tau_y(x)})/({x})\left(\nu(x)+{1}/{x}\right)\right)$.
		\item $|E| \le {C R(x)} \left( |D_y(x)| + \nu(x) + {1}/{x} \right)\big/{x}$.
	\end{enumerate}
\end{theorem}

\begin{proof}
	Throughout, $x \ge 1$ and $C$ denotes constants depending only on $\alpha$, $\zeta$, and $y$. Note $\lambda=\alpha s\le\alpha$. Since $h(x),s\in[0,1]$, we have $|\varepsilon(x)|\le1$ and $\nu(x)\le1$, and $\nu(x)\to0$ because $\bG(x)\in\RV_{-\lambda}$ gives $h(x)\to s$ by Proposition~\ref{prop:index}(c). Both $|\varepsilon(x)|$ and $|\bar e_y(x)|$ are at most $\nu(x)$, the second because it averages $\varepsilon(x)$ over $t\ge x$. Let $\eta(x) = \nu(x)+y/x$. 
	
	Define $I = \int_x^{x+y}h(t)\,dt = y(s+\bar{e}_y(x))$. The normalized error splits as $xE\big/R(x) = M(x) + Res(x)$, where $Res(x) = T_1 + T_2 + T_3$ with:
	\[ T_1 = \frac{(\theta^2-1)\tau_y(x)}{1+h(x)}, \quad T_2 = -\frac{(\theta-1)(1-h(x))\alpha I}{1+h(x)}, \quad T_3 = \left(1-\frac{\theta(1-h(x))}{1+h(x)}\right)r. \]
	
	$M(x)$ is obtained by setting $\theta=1$ and $r=0$ in $xE\big/R(x)$. Using $h(x)=s+\varepsilon(x)$, we have ${1}\big/({1+h(x)}) = {1}\big/({1+s}) + O(\nu(x))$. Then, the difference $|M(x) - D_y(x)/(1+s)|$ is bounded by $\nu(x)|D_y(x)| + O(\nu(x))$, confirming (a).
	
	The following asymptotic expansions are used for dealing with the residuals:
	\[ \theta-1 = \frac{\lambda y}{x} + O\left(\frac{\eta(x) y}{x}\right), \quad \theta^2-1 = \frac{2\lambda y}{x} + O\left(\frac{\eta(x) y}{x}\right), \quad r = \frac{\lambda(\lambda-1)y^2}{2x} + O\left(\frac{\eta(x) y^2}{x}\right). \]
	Then, substituting the previously obtained coefficients into the definitions of the residuals $T_1$, $T_2$, and $T_3$ yields:
	\[
	\begin{aligned}
		T_1 &= \left( \frac{2\lambda y}{x} + O\left(\frac{\eta(x) y}{x}\right) \right) \tau_y(x) \left( \frac{1}{1+s} + O(\nu(x)) \right) = \frac{2\lambda y \tau_y(x)}{(1+s)x} + O\left(\frac{\eta(x) \tau_y(x)}{x}\right) \\
		T_2 &= -\left( \frac{\lambda y}{x} + O\left(\frac{\eta(x) y}{x}\right) \right) \left( \frac{1-s}{1+s} + O(\nu(x)) \right) (\lambda y + O(\nu(x))) = -\frac{\lambda^2(1-s)y^2}{(1+s)x} + O\left(\frac{\eta(x)}{x}\right) \\
		T_3 &= \left( \frac{2s}{1+s} + O(\eta(x)) \right) \left( \frac{\lambda(\lambda-1)y^2}{2x} + O\left(\frac{\eta(x) y^2}{x}\right) \right) = \frac{s\lambda(\lambda-1)y^2}{(1+s)x} + O\left(\frac{\eta(x)}{x}\right).      
	\end{aligned}
	\]
	Summing these, the coefficient of ${y^2}\big/
	({(1+s)x})$ in $T_2+T_3$ simplifies to $K = -\lambda^2(1-s) + s\lambda(\lambda-1) = \lambda(2\lambda s-\lambda-s)$, yielding the expression for $Res(x)$ in (b).
	
	Finally, combining the bound $|M(x)| \le C(|D_y(x)|+\nu(x))$ from (a) and the estimate $|Res(x)| = O((1+\tau_y(x))/x)$ from (b), we note that $\tau_y(x) = D_y(x) + \lambda y(1-s) \le |D_y(x)| + C$. Thus, $(1+\tau_y(x))\big/x \le C(|D_y(x)| + 1/x)$. Then, applying the triangle inequality, we get:
	\[ \left| \frac{xE}{R(x)} \right| \le |M(x)| + |Res(x)| \le C\left(|D_y(x)| + \nu(x) + \frac{1}{x}\right). \]
	Multiplying by $R(x)\big/x$ provides the bound in (c).
\end{proof}

\begin{corollary}\label{cor:dens2}
	Assume that $F(x)$ admits a density $f(x)$ satisfying $x f(x)\big/\bF(x) = \lambda + \delta(x)$ for some $0 \le \lambda < \alpha$, where $\delta(x) \to 0$ as $x \to \infty$, and set $\nu_\delta(x) = \sup_{t \ge x} |\delta(t)|$. Then, for fixed $y > 0$,
	\[
	\frac{x E}{R(x)} = \frac{2\lambda y\,\bar{e}_y(x)}{1 + \lambda/\alpha} + O\bigl(\nu_\delta(x) + \nu(x)^2 + 1/x\bigr).
	\]
\end{corollary}

\begin{proof}
	Because $t f(t)/\bF(t) = \lambda + O(\nu_\delta(x))$ is bounded for $t \ge x$, integrating over $[x, x+y]$ yields $\bF(t) = \bF(x)\bigl(1 + O(y/x)\bigr)$ uniformly for $t \in [x, x+y]$, and hence
	\[
	\Delta F = \int_x^{x+y} f(t)\,dt = \int_x^{x+y} \bigl(\lambda + \delta(t)\bigr)\frac{\bF(t)}{t}\,dt = \frac{\bF(x)y}{x}\bigl(\lambda + O(\nu_\delta(x) + 1/x)\bigr).
	\]
	Multiplying by $x\big/\bG(x)$ and substituting $\bF(x)\big/\bG(x) = 1 - s - \varepsilon(x)$ gives
	\[
	\tau_y(x) = \lambda y(1 - s - \varepsilon(x)) + O\bigl(\nu_\delta(x) + 1/x\bigr),
	\]
	so that $\tau_y(x) - \lambda y(1-s) = -\lambda y\,\varepsilon(x) + O\bigl(\nu_\delta(x) + 1/x\bigr)$. Inserting this relation into Theorem~\ref{thm:rateform}, the $-\lambda y\,\varepsilon(x)$ and $+\lambda y\,\varepsilon(x)$ terms cancel identically in the numerator, leaving $2\lambda y\,\bar{e}_y(x)$ up to $O\bigl(\nu_\delta(x) + \nu(x)^2 + 1/x\bigr)$ since $2\alpha y\,\varepsilon(x)\bar{e}_y(x) = O(\nu(x)^2)$ and $\tau_y(x) = O(1)$. Finally, expanding $(1 + h(x))^{-1} = (1 + s + \varepsilon(x))^{-1} = (1 + s)^{-1} + O(\nu(x))$ and noting that $\bar{e}_y(x) = O(\nu(x))$ transfers the resulting $O(\nu(x)^2)$ cross-term into the remainder.
\end{proof}

The slope discrepancy in the Blackwell renewal law equals twice the window-averaged deviation of the local index from its limit, damped by the factor $1 + \lambda\big/\alpha$. Explicit second-order expansions for regularly varying and $\Gamma$-class tails, are presented in \cite[\S5]{CJO22}; Example~\ref{ex:pareto}
compares those specialized formulas with Corollary~\ref{cor:dens2}.

\begin{example}\label{ex:pareto}
	Let $\bF(x)=x^{-\beta}$ for $x\ge1$ with $\beta>\alpha$, and $m=\beta\big/(\beta-\alpha)$. Then $\bG(x)=mx^{-\alpha}-(m-1)x^{-\beta}$, $\lambda=\alpha$ and $s=1$, and
	\[
	R(x)=\frac{2x^{\alpha}}{m}+\frac{2m-3}{m^{2}}\,x^{2\alpha-\beta}+O\bigl(x^{3\alpha-2\beta}\bigr).
	\]
	A direct Taylor expansion of $E=R(x+y)-R(x)-\alpha yR(x)\big/x$ gives
	\[
	\frac{x\,E}{R(x)}=\frac{\alpha(\alpha-1)\,y^{2}}{2x}+\frac{(\beta-\alpha)(\beta-3\alpha)}{2\beta}\,y\,x^{\alpha-\beta}+o\bigl(x^{-1}+x^{\alpha-\beta}\bigr).
	\]
	Theorem~\ref{thm:rateform} returns the same expression: $\varepsilon(x)\sim-((\beta-\alpha)/\beta)x^{\alpha-\beta}$, $\tau_y(x)\sim(\beta-\alpha)y\,x^{\alpha-\beta}$, the numerator is approximately $((\beta-\alpha)(\beta-3\alpha)/\beta)\,y\,x^{\alpha-\beta}$, and the first term arises from $r$. Neither term can be dropped from the bound of Theorem~\ref{thm:rateform} unless $\alpha=1$ or $\beta=3\alpha$.
\end{example}

\subsection{When $\bG$ is only O-regularly varying}
Regular variation of $\bG(x)$ is the same as convergence of the index function $h(x)$, by Proposition~\ref{prop:index}(c). When $h(x)$ oscillates, the Blackwell law cannot have a constant slope, but it can still hold locally.

\begin{lemma}\label{lem:real}
	Let $h : [1, \infty) \to [0, 1)$ be locally absolutely continuous. There exists a unique $F(x)$ supported on $[1, \infty)$ with a density whose index function is $h(x)$ if and only if
	\begin{equation*}
		\textup{(a)}\ h(1) = 0, \qquad
		\textup{(b)}\ \int_{1}^{\infty} \frac{h(t)}{t} \, dt = \infty, \qquad
		\textup{(c)}\ x h'(x) \ge -\alpha h(x)\bigl(1 - h(x)\bigr) \ \text{a.e.}
	\end{equation*}
\end{lemma}
\begin{proof}
	For the sufficiency, define $\Upsilon(x) = \exp\left(-\alpha \int_{1}^{x} \frac{h(t)}{t} \, dt\right)$ and $\bar{F}(x) = (1 - h(x)\Upsilon(x)$ for $x \ge 1$. Since $\Upsilon'(x) = -\alpha h(x)\Upsilon(x)\big/ x$, differentiating $\bF(x)$ gives
	\[
	\bar{F}'(x) = -\frac{\Upsilon(x)}{x}\Bigl[x h'(x) + \alpha h(x)\bigl(1 - h(x)\bigr)\Bigr] \le 0 \quad \text{a.e.},
	\]
	where the inequality follows from \textup{(c)} and $\Upsilon(x) > 0$. Moreover, $\bar{F}(1) = 1 - h(1) = 1$ by \textup{(a)}, and $\lim \bar{F}(x) = 0$ since $\Upsilon(x) \to 0$ by \textup{(b)}. Thus $\bar{F}(x)$ is the tail of $F(x)$ on $[1, \infty)$. Its Williamson transform $\bar{G}(x)$ is the unique solution to $x y' = \alpha(\bar{F}(x) - y)$ with $y(1) = 1$. Since $\Upsilon(1) = 1$ and
	\[
	x\Upsilon'(x) = -\alpha h(x)\Upsilon(x) = \alpha\bigl(\bar{F}(x) - \Upsilon(x)\bigr),
	\]
	uniqueness forces $\bar{G}(x) = \Upsilon(x)$. Hence $\bar{F}(x) = (1 - h(x))\bar{G}(x)$, so $h(x)$ is the index function of $F(x)$.
	
	For the necessity, let $F(x)$ be supported on $[1, \infty)$ with density $f$ and Williamson transform $\bar{G}(x)$, so $\bar{F}(x) = \bigl(1 - h(x)\bigr)\bar{G}(x)$. Then:
	\begin{enumerate}
		\item The range of $h(x)$ is $[0,1)$ by Lemma~\ref{lem:id}(b).
		\item $\bar{F}(x)$ is absolutely continuous since $\bar{G}(x)$ is locally absolutely continuous and locally bounded away from $0$ by Lemma~\ref{lem:id}(c), which implies $h(x) = 1 - \bar{F}(x)\big/\bar{G}(x)$ is locally absolutely continuous.
		\item (a): Since $F(x)$ puts no mass on $[0, 1]$, $H(1) = \int_{[0, 1]} t^{\alpha} \, dF(t) = 0$, giving $\bar{G}(1) = \bar{F}(1) + H(1) = 1$ and $h(1) = H(1)\big/\bar{G}(1) = 0$.
		\item {(b)}: By Lemma~\ref{lem:id}(c) with $x_0 = 1$ and $\bar{G}(1) = 1$, we have $\bar{G}(x) = \exp\left(-\alpha \int_{1}^{x} \frac{h(t)}{t} \, dt\right)$. Since $\bar{G}(x) = P(XY > x) \to 0$ (Remark~\ref{rem:h}), the integral diverges to $\infty$.
		\item {(c)}: Differentiating $\bar{F}(x) = (1 - h(x))\bar{G}(x)$ and using $x\bar{G}'(x) = -\alpha h(x)\bar{G}(x)$ gives
		\[
		\bar{F}'(x) = -\frac{\bar{G}(x)}{x}\Bigl[x h'(x) + \alpha h(x)\bigl(1 - h(x)\bigr)\Bigr] \le 0 \quad \text{a.e.}
		\]
		Multiplying by $-x\big/{\bar{G}(x)} < 0$ yields $x h'(x) \ge -\alpha h(x)\bigl(1 - h(x)\bigr)$ almost everywhere. \qedhere
	\end{enumerate}
\end{proof}
By reducing the characterization of valid index functions to a simple differential inequality, the lemma shows that a remarkably broad class of functions can occur. In particular, the convergence of $h(x)$, which corresponds to the regular variation of $\bar{G}(x)$ (Proposition~\ref{prop:index}(c)), is merely one special case among many. Even an index function that oscillates indefinitely remains admissible, provided its rate of decrease never violates the lower bound set by the inequality, as illustrated in Examples~\ref{ex:osc}(1). This distinction highlights a key limitation of earlier Blackwell-type renewal results, such as those in \cite{JMNO20} because they assume $xH'(x)\big/H(x) \to \theta$, both $H(x)$ and $\bar{G}(x)$ are forced to be regularly varying, leaving those theorems unable to capture behaviors with a wandering slope.

\begin{theorem}\label{thm:local}
	For every $F(x)$ define $E_{\ploc}(x;y)=R(x+y)-R(x)-\lambda(x)\,yR(x)\big/x$ with $\lambda(x)=\alpha h(x)$, that is, the quantity $E$ of Theorem~\ref{thm:second} with the slope $\lambda$ replaced by the local slope $\lambda(x)$, and $\mathcal W_x(B)=\sup_{0<y\le B}|w_y(x)|$. For every $B>0$ there is $C=C(\alpha,B)$ such that, for $x\ge1$,
	\[
	\frac{1}{2}e^{-2\alpha B}\mathcal W_x(B)-\frac{CB^2}{x}\ \le\ \sup_{0<y\le B}\Bigl|\frac{x\,E_{\ploc}(x;y)}{R(x)}\Bigr|\ \le\ C\Bigl(\mathcal W_x(B)+\frac1x\Bigr).
	\]
	In particular $xE_{\ploc}\big/R(x)\to0$ locally uniformly in $y$ if and only if $x(h(x+y)-h(x))\to0$ locally uniformly in $y$. If moreover $\liminf_x h(x)>0$, either condition gives $R(x+y)-R(x)\sim\alpha h(x)yR(x)\big/x$.
\end{theorem}
\begin{proof}
	Fix $x\geq1$ and $0<y\leq B$. Then $y\big/x\leq B$, so Lemma~\ref{lem:incr}(c) with $\zeta=B$ gives $|r|\leq CB^2\big/x$ with $C=C(\alpha,B)$, and $1\leq\theta\leq(1+B)^{\alpha}$. Take $\lambda=\lambda(x)=\alpha h(x)$ in Theorem~\ref{thm:second}, so that $\lambda$ is evaluated at the base point $x$ and is a constant with respect to the integration variable $t$. Let $y'$ denote a window length in $[0,y]$. With $\lambda(x)=\alpha h(x)$ we have $\alpha h(t)-\lambda(x)=\alpha(h(t)-h(x))$, and the substitution $t=x+y'$ gives
	\[
	\int_x^{x+y}\bigl(\alpha h(t)-\lambda(x)\bigr)dt=\alpha\int_0^{y}\bigl(h(x+y')-h(x)\bigr)dy'=\frac{\alpha}{x}\int_0^{y}w_{y'}(x)\,dy'.
	\]
	Hence, by Theorem~\ref{thm:second},
	\[
	\frac{x\,E_{\ploc}(x;y)}{R(x)}=\frac{\theta\,w_y(x)}{1+h(x)}+\frac{\alpha}{x}\int_0^{y}w_{y'}(x)\,dy'+r .
	\]
	The upper bound follows since $\theta\le (1+B)^{\alpha}$ and $1+h(x)\ge1$, the terms $T_1$, $T_2$ and $T_3$ defined in the proof of Theorem~ \ref{thm:rateform} are at most $(1+B)^{\alpha}\mathcal W_x(B)$, $\alpha B\mathcal W_x(B)\big/x\leq\alpha B\mathcal W_x(B)$ and $CB^2\big/x$, respectively. This gives the right-hand inequality after enlarging $C$.
	
	For the lower bound, let $N=\sup_{0<y\le B}|xE_{\ploc}(x;y)/R(x)|$. Since $1\le\theta$ and $1+h(x)<2$, the identity gives, for every $0<y\le B$,
	\[
	|w_y(x)|\le 2N+\frac{2CB^2}{x}+\frac{2\alpha}{x}\int_0^{y}|w_{y'}(x)|\,dy'.
	\]
	We use Gronwall's inequality \cite{Gro19} in the following form: if $u:[0,B]\to[0,\infty)$ is bounded and measurable, $a,b\ge0$ are constants, and $u(y)\le a+b\int_0^yu(s)\,ds$ for all $y\in[0,B]$, then $u(y)\le a\,e^{by}$ for all $y\in[0,B]$.
	Take $u(y)=\sup_{0<y'\le y}|w_{y'}(x)|$, which is nondecreasing, hence measurable, and bounded by $x$ because $0\le h(x)<1$. Take the constants $a=2N+2CB^2\big/x$ and $b=2\alpha\big/x$. Since the right side of that display is nondecreasing in $y$, the display holds with $u(y)$ on the left, that is, $u(y)\le a+b\int_0^yu(s)\,ds$ on $[0,B]$. Therefore, because $x\geq1$,
	\[
	\mathcal W_x(B)\le\Bigl(2N+\frac{2CB^2}{x}\Bigr)e^{2\alpha B/x}\le 2e^{2\alpha B}\Bigl(N+\frac{CB^2}{x}\Bigr).
	\]
	Solving for $N$ gives $N\geq e^{-2\alpha B}\mathcal W_x(B)\big/2-CB^2\big/x$, the left-hand inequality.
\end{proof}
Theorem~\ref{thm:local} is a characterization inside the class of O-regularly varying laws. With the dynamic slope $\alpha h(x)$, which has no limit unless $\bG(x)$ is regularly varying, the local Blackwell law holds if and only if the increments of $h(x)$ over windows of fixed length are $o(1/x)$, that is, if and only if $x(h(x+y)-h(x))\to0$ locally uniformly in $y$.
Two classes of slowly varying index functions are natural here, and they behave differently. Recall that $L>0$ is {slowly varying in the Karamata sense} if $L(\lambda x)\big/L(x)\to1$ for every $\lambda>0$, and {slowly varying in the Zygmund sense} \cite[eq.~(1)]{Sen19} if for every $\epsilon>0$ the function $x^{\epsilon}L(x)$ is eventually nondecreasing and $x^{-\epsilon}L(x)$ is eventually nonincreasing. The Zygmund class is a subclass of the Karamata class \cite{Sen19}. The next result holds for the larger class but speaks about multiplicative windows $[x,\lambda x]$.

\begin{proposition}\label{prop:mult}
	Let $\lambda>0$ and $h(x)$ be slowly varying in the Karamata sense with $\liminf_x h(x)>0$. Then, uniformly for $\lambda$ in compact subsets of $(0,\infty)$,
	\[
	\frac{R(\lambda x)}{R(x)}=\lambda^{\alpha h(x)}\,(1+o(1)).
	\]
\end{proposition}
\begin{proof}
	The uniform convergence theorem \cite[Thm~1.2.1]{BGT87} applies to the measurable slowly varying function $h(x)$ and gives $h(xe^{v})=h(x)(1+o(1))$ uniformly for $v$ in compacts. By Proposition~\ref{prop:index}(a), $\log\bigl(\bG(\lambda x)/\bG(x)\bigr)=-\alpha\int_0^{\log\lambda}h(xe^{v})\,dv$ (an oriented integral if $\lambda<1$). Since $h(x)\le1$, the integral equals $h(x)\log\lambda+o(1)$ uniformly, and so $\bG(\lambda x)\big/\bG(x)=\lambda^{-\alpha h(x)}e^{o(1)}$. Also $h(\lambda x)-h(x)=h(x)\,o(1)$, so $(1+h(\lambda x))/(1+h(x))\to1$. Finally $R(x)=(1+h(x))/\bG(x)$.
\end{proof}

The hypothesis $\liminf_x h(x)>0$ makes $h(x)$ eventually positive, which the definition of slow variation requires, and it is the hypothesis under which the last assertion of Theorem~\ref{thm:local} is stated. The proposition is short, but it is worth stating for two reasons. First, it fills a gap: Theorem~\ref{thm:blackwell} gives the constant-slope Blackwell law for regularly varying $\bG(x)$ and Theorem~\ref{thm:local} gives the additive law with wandering slope, but neither covers a slowly oscillating $h(x)$ without control of the window mass, and the proposition does, with no window-mass condition. Second, it contrasts with the additive law (Remark~\ref{rem:contrast}).

\begin{remark}\label{rem:contrast}
	Proposition~\ref{prop:mult} and Theorem~\ref{thm:local} describe the same local exponent $\alpha h(x)$ on two different scales, and they have different hypotheses. On the multiplicative scale $[x,\lambda x]$ slow variation of $h(x)$ in the Karamata sense suffices, because the mass of $F(x)$ in a window of fixed length $y$ is invisible once the window is averaged over the logarithmic scale. On the additive scale $[x,x+y]$ the local mass of $F(x)$ decides, and the increment condition $x(h(x+y)-h(x))\to0$ is necessary and sufficient.
\end{remark}

\begin{corollary}\label{cor:zyg}
	Let $h(x)$ be slowly varying in the Zygmund sense with $\liminf_x h(x)>0$. Then $x(h(x+y)-h(x))\to0$ locally uniformly in $y$, and
	\[
	R(x+y)-R(x)\sim\alpha\,h(x)\,y\,\frac{R(x)}{x},
	\]
	locally uniformly in $y\in(0,A]$ for a fixed but arbitrary $A>0$.
\end{corollary}
\begin{proof}
	Fix $A > 0$ and $0 < \epsilon \le 1$. Since $h(x)$ is slowly varying in the Zygmund sense, there exists $x_0 = x_0(\epsilon) > 0$ such that $x^{\epsilon}h(x)$ is nondecreasing and $x^{-\epsilon}h(x)$ is nonincreasing on $[x_0, \infty)$. For $x\ge x_0$ and $y>0$, the first property gives $x^{\epsilon}h(x)\le(x+y)^{\epsilon}h(x+y)$ and the second gives $x^{-\epsilon}h(x)\ge(x+y)^{-\epsilon}h(x+y)$. Dividing by $h(x)>0$ and writing $t=y\big/x$,
	\[
	(1+t)^{-\epsilon}\ \le\ \frac{h(x+y)}{h(x)}\ \le\ (1+t)^{\epsilon}.
	\]
	For any $t \ge 0$, Bernoulli's inequality yields $(1+t)^{\epsilon} \le 1 + \epsilon t$, while convexity of $s \mapsto (1+t)^{-s}$ on $[0,1]$ implies $(1+t)^{-\epsilon} \ge 1 - \epsilon t$. Taking $t = y\big/x$ and combining these bounds with the Zygmund monotonicity estimates $(1+y/x)^{-\epsilon} \le h(x+y)\big/h(x) \le (1+y/x)^{\epsilon}$ gives $\bigl|h(x+y)/h(x) - 1\bigr| \le \epsilon y\big/x$ for all $x \ge x_0(\epsilon)$ and $y > 0$. Since $0 \le h(x) < 1$, it follows that
	\[
	|w_y(x)| = x\,h(x)\Bigl|\frac{h(x+y)}{h(x)}-1\Bigr| \le \epsilon\,y\,h(x) \le \epsilon A, \qquad 0 < y \le A,\ x \ge x_0(\epsilon).
	\]
	Because the threshold $x_0(\epsilon)$ is independent of $y$, it follows that $\sup_{0 < y \le A} \vert{}w_y(x)\vert{} \le \epsilon A$ for all $x \ge x_0(\epsilon)$. Since $\epsilon > 0$ is arbitrary, we conclude that $x\bigl(h(x+y) - h(x)\bigr) \to 0$ uniformly in $y \in (0, A]$, so Theorem~\ref{thm:local} applies.
\end{proof}

\begin{remark}\label{rem:karamata}
	Corollary~\ref{cor:zyg} does not hold for Karamata slowly varying $h(x)$ with $\liminf_x h(x)>0$. Example~\ref{ex:notenough} is a regularly varying tail with $\alpha=1$ and $1<\beta<2$, so $h$ converges to a constant in $(0,1)$ and is therefore slowly varying in the Karamata sense, yet $R(x+1)-R(x)$ is unbounded along a sequence, so no Blackwell law holds.
	Seneta's Theorem~2 in \cite{Sen19} states that the increment condition is also sufficient for Zygmund slow variation. It cannot hold without a uniform bound of the form $|h(x+y)-h(x)|\le\delta y\big/x$ for small $y$. The function $h(x)=1\big/2+x^{-2}\sin(x^{3})$ is positive and satisfies $x(h(x+y)-h(x))\to0$ uniformly in $y\in[0,A]$, yet $x^{\epsilon}h(x)$ has derivative $3x^{\epsilon}\cos(x^3)+O(x^{\epsilon-1})$ and is not eventually monotone. We use only the implication proved in Corollary~\ref{cor:zyg}. The condition $\liminf_x h(x)>0$ cannot be dropped either, by Examples~\ref{ex:osc}-3, below: with $\liminf_x h(x)=0$ the equivalence in Theorem~\ref{thm:local} still holds, but its last assertion fails.
\end{remark}

\begin{examples}\label{ex:osc}~
	\begin{enumerate}
		\item 	Fix $0<c\le3\alpha\big/4$ and $v_0>0$, and define $h(x)$ in the variable $v=\log x$ by $h(v)=v\big/(2v_0)$ on $[0,v_0]$ and $h(v)=1\big/2+\sin(c\log(1+v-v_0))\big/4$ for $v>v_0$. Then $h(x)$ is continuous with $h(1)=0$ and values in $[1/4,3/4]$ for $v>v_0$. Since $dh(v)\big/dv\ge-c\big/4\ge-3\alpha\big/16$ and $h(v)(1-h(v))\ge3\big/16$ on $[1/4,3/4]$, the inequality of Lemma~\ref{lem:real} holds, so a unique $F(x)$ with density has this index function.
		
		The phase $c\log(1+v-v_0)$ has derivative tending to $0$, so $h$ is almost constant on every window of fixed logarithmic length, and $\sin$ takes the values $\pm1$ infinitely often. Hence $h^+=3\big/4$ and $h^-=3\big/4$, and Proposition~\ref{prop:index} gives $\rho^+(\bG)=3\alpha\big/4$ and $\rho^-(\bG)=\alpha\big/4$: $\bG$ is O-regularly varying and not regularly varying. Because $1-h\in[1/4,3/4]$, $\bF\asymp\bG$, and Theorem~\ref{thm:Rindex}(a) gives $R(x)\asymp1\big/\bF(x)$ with $\kappa^-(R)=\alpha\big/4$ and $\kappa^+(R)=3\alpha\big/4$. So $R(x)$ is O-regularly varying with indices $\alpha\big/4$ and $3\alpha\big/4$, and not regularly varying. It oscillates between two power laws. Yet $w_y(x)=(dh/dv)\,y\,(1+o(1))=O(1/v)\to0$, and Theorem~\ref{thm:local} gives
		\[
		R(x+y)-R(x)\ \sim\ \alpha\,h(x)\,y\,\frac{R(x)}{x},
		\]
		with slope $\alpha h(x)$ wandering between $\alpha\big/4$ and $3\alpha\big/4$ forever. By Proposition~\ref{prop:one}, no constant slope works.
		
		\item Take the tail of Examples~\ref{sec3:ex}-2, $\alpha=2$ and $\bF(x)=x^{-1}(2+\sin\log x)/2$ for $x\ge1$. An exact computation gives $W(x)=x(1+(\sin v-\cos v)/4)-1/4$ with $v=\log x$, hence
		\[
		h(x)=1-\frac{2+\sin v}{4+\sin v-\cos v-1/x}.
		\]
		Taking $x\to\infty$, we get $h_\infty(v) = (2 - \cos v)\big/(4 + \sin v - \cos v)$, a nonconstant periodic function of $v$. So, the scaled increment $w_y(x) \to y\,h_\infty'(v)$ fails to vanish as $x \to \infty$, when considering sequences with $\log x \equiv v \pmod{2\pi}$. Consequently, the lower bound in Theorem~\ref{thm:local} implies that $x E_{\ploc}(x)\big/R(x)$ does not tend to $0$, while Proposition~\ref{prop:one} rules out the existence of a constant asymptotic slope. Thus, the increments of $R(x)$ exhibit a log-periodic modulation that cannot be captured by the local slope $\alpha h(x)$ alone. Ultimately, it is the rate at which $h(x)$ oscillates on the logarithmic scale that distinguishes the present example from the preceding one.
		
		\item 	Let $\alpha>0$, $B(t)=1\big/\log t$, $x_k=2^{2^k}$ for $k\ge2$, $I_k=[x_k,x_k+1]$, $m_k=1\big/(x_k(\log x_k)^{3/2})$ and $\eta_k=m_k\big/B(x_k)=1\big/(x_k(\log x_k)^{1/2})$. Define $P_k=\prod_{j\le k}(1-\eta_j)$ and $P_1=1$. Define $\bF(x)=1$ on $[0,e]$, $\bF(x)=B(x)\,P_k$ for $x\in[e,\infty)$ outside the windows, where $k$ counts the windows to the left of $x$, and $\bF(x)=B(x)P_{k-1}\bigl(1-\eta_k(x-x_k)\bigr)$ on $I_k$. Then $\bF(x)$ is continuous, positive and nonincreasing, so it is the tail of a distribution. Since $\sum\eta_k<\infty$, $P_k\to P_\infty>0$ and $\bF(x)\sim P_\infty\big/\log x$. Hence $\bG(x)\sim P_\infty\big/\log x$ is slowly varying, the window masses contribute $x_k^{\alpha}\Delta F=O(x_k^{\alpha}m_k)=o(x_k^{\alpha}/\log^{2}x_k)$ and then $H(x)=\int t^\alpha dF(x)\sim P_\infty x^{\alpha}\big/(\alpha\log^2x)$, and
		\[
		h(x)=\frac{x^{-\alpha}H(x)}{\bG(x)}\sim\frac1{\alpha\log x}.
		\]
		So $h(x)$ is slowly varying in the Karamata sense, with $h(x)\to0$ and $\liminf_x h(x)=0$.
		The mass of the window $I_k$ is $\Delta F\sim P_\infty m_k$, so $h(x)$ jumps by about $\Delta F\big/\bG(x)\sim m_k\log x_k=x_k^{-1}(\log x_k)^{-1/2}$ across $I_k$, and by Lemma~\ref{lem:second}(b) $w_y(x_k)=x_k\Delta h\sim(\log x_k)^{-1/2}\to0$; away from the windows $|w_y|=O(1/\log^2x)$. Hence $x(h(x+y)-h(x))\to0$ locally uniformly in $y$, and by Theorem~\ref{thm:local}, $xE_{\ploc}\big/R(x)\to0$. But the first term of Lemma~\ref{lem:second}(a) at $x=x_k$, $y=1$ is
		\[
		\frac{h(x_k+1)-h(x_k)}{\bG(x_k+1)}\sim\frac{\Delta F}{\bG^{2}}\sim\frac{(\log x_k)^{1/2}}{P_\infty\,x_k},
		\]
		while $\alpha h(x_k)R(x_k)\big/x_k\sim1/(P_\infty x_k)$ because $R(x)\sim\log x/P_\infty$. Therefore
		\[
		\frac{R(x_k+1)-R(x_k)}{\alpha\,h(x_k)\,R(x_k)/x_k}\ \ge\ c\,(\log x_k)^{1/2}\longrightarrow\infty,
		\]
		and the asymptotic relation of Theorem~\ref{thm:local} fails. The reason is that the local slope $\alpha h(x)R\big/x$ is itself $o(R(x)/x)$ here. The condition on $h(x)$ gives only $xE_{\ploc}\big/R(x)\to0$, which does not bound $E_{\ploc}$ by $o(h(x)R(x)/x)$, and this is what the asymptotic relation requires.
	\end{enumerate}
	
\end{examples}

\section{Concluding remarks}
\label{sec:discussion}

This paper reformulates the analysis of the Kendall renewal function $R(x)$ of a distribution $F(x)$ in terms of a single bounded index function $h(x)$. Because $R(x) = (1+h(x))\big/\bar{G}(x)$ and $x\bar{G}'(x) = -\alpha h(x)\bar{G}(x)$. Every question concerning the increments of $R(x)$ reduces to tracking the evolution of $h(x)$. Lemma~\ref{lem:real} establishes that $h(x)$ is constrained solely by the differential inequality $xh'(x) \ge -\alpha h(x)(1-h(x))$. Classical regular variation, which requires $h(x)$ to converge, therefore represents only a narrow subclass of admissible behaviors. Accordingly, the Blackwell-type laws established here for regularly varying $\bar{G}(x)$ sit inside a far broader family of index functions.

A Blackwell-type law imposes two distinct requirements that need not hold simultaneously. Regular variation of $\bar{G}(x)$ fixes the asymptotic index, $h(x) \to \lambda\big/\alpha$, whereas the renewal law also constrains the mass assigned by $F(x)$ to a window of length $y$, namely $x\Delta F\big/\bar{G}(x) \to \lambda y(1-\lambda/\alpha)$. Examples~\ref{ex:notenough}-1 demonstrates that the first condition does not imply the second, while Examples~\ref{ex:notenough}-2 shows that a distribution with a highly irregular density can nevertheless satisfy both. Theorem~\ref{thm:rateform} quantifies the discrepancy between these two regimes: the leading term is governed by the deviation $D_y(x)$ of the window mass from the value predicted by a constant index, while all geometric remainder effects are absorbed into a residual of order $(1+\tau_y(x))\big/x$. Consequently, verifying a Blackwell-type law depends entirely on the window mass of $F(x)$, with the smoothness of the underlying density playing no role in the criterion.

When $h(x)$ fails to converge, the increments of $R(x)$ can still obey an asymptotic law, provided the slope is allowed to vary. If $h(x)$ oscillates slowly, then $R(x+y) - R(x) \sim \alpha h(x)\, y R(x)\big/x$ with a persistently fluctuating slope (Theorem~\ref{thm:local} and Examples~\ref{ex:osc}-1), and no constant slope can suffice (Proposition~\ref{prop:one}). By contrast, when $h(x)$ oscillates on the logarithmic scale, as in Examples~\ref{ex:notenough}-3, the increments remain linear in $y$, but the slope ceases to be $\alpha h(x)$; instead, it incorporates the derivative of the limiting profile and fluctuates across $[0.583, 1.393]$ around a mean of $1$. Ultimately, the rate of oscillation of $h(x)$ on the $\log x$ scale separates these two regimes.

The pioneering characterization of slope functions established in Theorem~\ref{thm:local} invites further investigation toward a complete classification under O-regular variation, for which the exact identity in Theorem~\ref{thm:second} serves as a natural starting point. Moreover, in the regime where $\liminf_{x} h(x) = 0$, the leading term $\alpha h(x)$ can fall below the error bound controlled by the regularity condition on $h(x)$, causing the local renewal law to break down. Identifying the sharp threshold condition under which the local law persists in this degenerate regime therefore remains an open problem.

\section*{Declaration of generative AI and AI-assisted technologies in the manuscript preparation process}

During the preparation of this work, the author used Claude Sonnet 5.5 (Anthropic), accessed through claude.ai in 2026 for assisting with drafting and editing the text, constructing and checking examples, and formatting the LaTeX source. The author reviewed and edited the output as needed and take full responsibility for the content of the published article.



\end{document}